%% file: ThetAZ.tex
\documentclass[a4paper,10pt]{amsart}
\usepackage[utf8]{inputenc} 
\usepackage[T1]{fontenc}
\usepackage{mathtools,amssymb,amsthm} 
\usepackage{microtype}
\usepackage{todonotes}
\usepackage{mathrsfs} 
\usepackage[all]{xy}
\usepackage{tikz-cd}
\usepackage{hyperref}

\input{macros.tex}

\title[ThetAZ]{A remark on the explicit local theta correspondence}
\author{Thomas Lanard}
\address{
Laboratoire de Math\'ematiques de Versailles, 
UVSQ, 
CNRS, 
Universit\'e Paris-Saclay,
78035 Versailles, France}
\email{thomas.lanard@uvsq.fr}

\author{Alberto Mínguez}
\address{Departamento de \'Algebra and Instituto de Matem\'aticas (IMUS), Universidad de Sevilla, C/ Tarfia s/n, 41012 Sevilla}
\email{aminguez@us.es}

\begin{document}

\begin{abstract}
  We describe the local theta correspondence for symplectic--ortho\-gonal and unitary dual pairs over a nonarchimedean local field of characteristic zero in terms of the Aubert--Zelevinsky duality. More precisely, we show that the theta lift of an irreducible representation is obtained by applying the combinatorial involution of Lanard--M\'inguez, which computes the Aubert--Zelevinsky duality, twice to a truncation of the multisegment parametrizing it, adding or removing one centered segment in between, together with a few elementary operations on signs. Along the way, we combine the formulas of Atobe--Gan and Baki\'c--Hanzer into a single algorithm which computes the first-occurrence indices and all nonzero theta lifts of an irreducible representation.
\end{abstract}

\maketitle

\tableofcontents

\section*{Introduction}
The local theta correspondence, introduced by Roger Howe \cite{Howe1979} in the 1970s, relates representations of classical groups defined over a local field through the Weil representation. At its foundation lies the Howe duality conjecture, now a theorem: given an irreducible reductive dual pair $(G,H)$, if the theta lift $\Theta(\pi)$ of a (smooth complex) irreducible representation $\pi$ of $G$ is nonzero, then it has a unique irreducible quotient, denoted $\theta(\pi)$, and the map $\pi \mapsto \theta(\pi)$ is a bijection between certain sets of irreducible representations of $G$ and $H$.

The Howe duality conjecture has been very well studied since then: it was proved by Howe, Waldspurger, Gan--Takeda and Gan--Sun \cite{Howe1989, Waldspurger1990, GanTakeda, GanSun}. It gives rise to a correspondence whose explicit description is a central problem in the theory: one wants to determine when theta lifts are nonzero and determine the map $\pi \mapsto \theta(\pi)$ in terms of Langlands data. For symplectic--orthogonal and unitary dual pairs over a nonarchimedean field $F$ of characteristic $0$, this problem has been solved thanks to the work of Atobe--Gan \cite{AtobeGan} in the tempered case, and Baki\'c--Hanzer \cite{BakicHanzer} in general.

On the other hand, for a reductive group $G$ we have at our disposal the Aubert--Zelevinsky duality. It is an involution, denoted $\pi \mapsto \hat\pi$, on the set of irreducible representations of $G$, and fixes the set of supercuspidal representations \cite{Au}. Again, there are explicit algorithms computing this involution in terms of
Langlands data when $G$ is symplectic or split odd special orthogonal \cite{lanardminguez2025,bonnel}. The corresponding combinatorial involution, denoted by $\AD$, is expected to compute the Aubert--Zelevinsky duality for the other classical groups considered here as well.

The goal of this paper is to relate these two algorithms. More precisely, we describe the theta lift of any irreducible representation of the groups under consideration in terms of $\AD$ and a few simple operations. The proof compares the algorithms in \cite{AtobeGan} and \cite{BakicHanzer} with those in \cite{lanardminguez2025, bonnel}.

Let us now describe our main result in more detail. For simplicity, in this introduction we state the result for unitary pairs and for pairs $(\Sp(W_n),\Oo(V_m))$ with $m$ even. The general case is treated in Sections~3 and~4.  Instead of working with the usual Langlands data, in  \cite{lanardminguez2025}, we found it more intuitive to use symmetric multisegments with signs. Given an irreducible representation $\pi$ of one of the groups considered here, its local Langlands transfer to a general linear group is self-dual, or conjugate self-dual in the unitary case. Its multisegment $\m$ in the Zelevinsky classification is therefore symmetric with respect to the corresponding duality. The multisegment $\m$ alone only determines  the $L$-packet to which $\pi$ belongs, so to determine $\pi$ inside the packet we need to take into consideration a character $\eta$ of the component group of the Langlands parameter of $\pi$. Here we view $\eta$ as a collection of signs on the distinct centered segments of $\m$ and write $\pi=L(D)$, where $D=(\m,\eta)$ is the resulting
symmetric multisegment with signs, as in Section~\ref{sec:symmetrization}. 

In the local theta correspondence it is fruitful to fix the source $G(W_n)$ and let the target $H(V_m)$ vary in one of the two Witt towers. 
Fix a non-trivial additive character $\psi$ of $F$ and splitting characters $\chi_{V_m},\chi_{W_n}$ as in \cite[§3.2]{GanIchino}; they determine the Weil representation, hence the theta lifts. Put \(\chi=\chi_{V_m}^{-1}\chi_{W_n}\). In the notation of Section~\ref{sec:theta}, set $l=n+\epsilon_0-m$. Throughout, \(l\) has the parity prescribed by the dual pair.

Following Atobe--Gan \cite[\S2.10]{AtobeGan}, we denote the two families of lifts by $\theta_l^\diamondsuit(\pi)$, with $\diamondsuit\in\{\down,\up\}$.   The lift $\theta_l^\diamondsuit(\pi)$ is nonzero exactly when $l\le l^\diamondsuit(\pi)$, and if we write $l(\pi)=l^{\down}(\pi)$, the conservation relation gives $l^{\up}(\pi)=-l(\pi)-2$ \cite{SunZhu}.

On symmetric multisegments with signs we use the following three simple operations:
\begin{itemize}
  \item For each integer $h$, put $S_h=[-(h-1)/2,(h-1)/2]_{\chi_{V_m}}$. For a symmetric multisegment with signs $D$, the truncation $D_{\le h}$ consists of the segments of $D$ contained in $S_h$, with their multiplicities and signs.
  \item The involution $\iota$ changes the sign $\eta$ of every centered segment carrying a sign.
\item The map $C_V$ is a sign correction, which is trivial whenever $l$ is odd. More precisely, it sends $(\m,\eta)$ to $(\m,C_V(\eta))$. On a centered segment $\Delta=[-(d-1)/2,(d-1)/2]_\rho$ carrying a sign, we set $C_V(\eta)(\Delta)=c_{\rho,d}\eta(\Delta)$, where $c_{\rho,d}$ is the sign defined at the end of Section \ref{sec:chains}.

\end{itemize}

The integer $l(\pi)$ can be computed using Remark~\ref{rem:algoChains} and
Proposition~\ref{prop:lpi}. It is also characterized by Proposition~\ref{prop:ADlpi}: for $D=L(\pi)$ and every positive $h$ of the prescribed parity,
\[
  S_h\in\AD(D_{\le h})\quad\Longleftrightarrow\quad h\le l(\pi).
\]
Write $S_h^s$ for $S_h$ with sign $s$. For $l(\pi)\ge0$, let $s_h$ be the sign given by Definition~\ref{def:sign}.

\begin{thm}[{Theorem \ref{thm:thetAZ}}]
  \label{thm:ThetAZintro}
Let $\pi = L(D)$ be an irreducible representation of $G(W_n)$ with signed
multisegment $D$. Let $l \in \ZZ$ and set $h=|l|$.

Assume that $l(\pi)\ge 0$ (the case $l(\pi)=-1$ is similar but requires a precise definition of the sign $s_h$; it is treated in Theorem \ref{thm:thetAZ}).
     \begin{enumerate}
        \item \textbf{Going-down tower, low rank.} If $l(\pi) \ge l>0$, then
        \[
           \theta^{\down}_l(\pi)= L(\chi C_V((D-D_{\le h}) + \iota(\AD(\AD(D_{\le h}) - S_h)))).
        \]
        \item \textbf{Going-down tower, high rank.} If $l\le 0$, then
        \[
            \theta^{\down}_l(\pi)= L(\chi C_V((D-D_{\le h}) + \iota(\AD(\AD(D_{\le h}) + S_h^{s_h})))).
        \]
        \item \textbf{Going-up tower.} If $l\le -l(\pi)-2$, then
        \[
            \theta^{\up}_l(\pi)= L(\chi C_V((D-D_{\le h}) + \iota(\AD(\AD(D_{\le h}) + S_h^{-s_h})))).
        \]
     \end{enumerate}
\end{thm}

In each of the three formulas, we apply $\AD$ to the signed truncation $D_{\le h}$, add or remove one copy of the centered segment $S_{h}$, and apply $\AD$ again.

\begin{rem}
  A similar description holds for type II dual pairs $(\GL_n(F),\GL_{n+h}(F))$ with $h>0$ (see Remark~\ref{rem:typeII}). Let $\pi \in \Irr(\GL_n(F))$ and write $\pi^{\vee} = L(\m)$. Let $\m \mapsto \m^t$ denote the Zelevinsky involution on multisegments, computed by the M{\oe}glin--Waldspurger algorithm \cite{MW}. Set $S_h=\left[\frac{1-h}{2},\frac{h-1}{2}\right]_{\mathbf 1}$, and let $\m_{\le h}$ consist of the segments of $\m$ contained in $S_h$, counted with multiplicity. Then

\[
  \theta_{n+h}(\pi)=L \left( (\m - \m_{\le h}) + ((\m_{\le h})^t + S_h)^t\right).
\]
\end{rem}

\begin{rem}
  For unipotent representations of finite symplectic--even orthogonal
dual pairs, the same truncation procedure, with Alvis--Curtis duality
in place of Aubert--Zelevinsky duality, determines the first occurrence
in each Witt tower and selects an irreducible constituent at every rank
from first occurrence onwards. This constituent agrees with Pan's
$\underline{\theta}$-lift (\cite{PanEta}) whenever the latter is defined
(see Remark~\ref{rem:finiteHowe}).
\end{rem}

Section~3 brings the formulas of Atobe--Gan \cite{AtobeGan} and Baki\'c--Hanzer \cite{BakicHanzer} together in a single algorithm on signed multisegments. Among chains with an admissible last segment, the maximal length determines the first occurrence. We illustrate this in an example.

\smallskip
\noindent\textit{Example.}
Consider $\mathrm{Sp}_{30}(F)$ and the even orthogonal towers with
$\chi_{V_m}=\chi_{W_n}=1$, so that $\chi=1$ and $C_V$ is the identity. Take the Langlands
subrepresentation
\[
   \pi=L\bigl([-3,-2]+[-3,-1]+[-2,1];\tau\bigr),
\]
where $\tau$ is the tempered representation of $\mathrm{Sp}_{12}(F)$
with parameter $S_9^-\oplus S_3^+\oplus S_1^-$.
To form the signed multisegment $D$ of $\pi$, we pair each
inducing segment $[a,b]$ with its dual $[-b,-a]$ and identify each $S_d$
with the centered segment $S_d=[-(d-1)/2,(d-1)/2]$, keeping its sign. Thus
\[
\begin{aligned}
 D={}& S_9^-+S_3^++S_1^- + \bigl([-3,-2]+[2,3]\bigr)\\
     &{}+\bigl([-3,-1]+[1,3]\bigr)+\bigl([-2,1]+[-1,2]\bigr).
\end{aligned}
\]

It is ordered by a specific order $\prec$ recalled in Section \ref{sec:labelseg}. Here it gives
\[
\begin{aligned}
& [2,3] \succ [1,3] \succ [-1,2] \succ S_9^- \succ S_3^+ \succ S_1^-\\
  &\succ [-2,1] \succ [-3,-2] \succ [-3,-1].
\end{aligned}
\]
Proposition \ref{prop:lpi} says that $l(\pi)=2r-1$, where $r$ is the length of the longest chain $\Delta_1 \succ \cdots \succ\Delta_r$ satisfying $e(\Delta_{i}) = e(\Delta_{i+1}) +1$; if $\Delta_{i}$ and $\Delta_{i+1}$ have signs, then these signs are opposite; and $\Delta_r = S_1$ (plus an extra condition on labels explained in Section \ref{sec:chains}). Here, a chain of maximal length is $[2,3] \succ [-1,2] \succ S_3^+ \succ S_1^- $. Thus $r=4$ and $l(\pi)=2\cdot4-1=7$.

From these chains, an explicit algorithm (unifying the ones of Atobe--Gan  \cite{AtobeGan} and Baki\'c--Hanzer \cite{BakicHanzer}) is given in Proposition \ref{prop:thetacomb}. For instance here, to compute the first theta lift in the going-down tower, we remove the endpoints of the segments in this chain and the initial points of their duals. The diagram below illustrates this operation.

\begin{center}
\begin{tikzpicture}[
    x=.60cm,y=.49cm,
    segment/.style={black,line width=.75pt,line cap=round},
    guide/.style={black!38,dashed,very thin},
    chain/.style={green!55!black,opacity=.28,line width=4.6pt,
                  line cap=round,line join=round},
    sign/.style={anchor=west,inner sep=0pt,font=\small}]

  \begin{scope}
    \node at (0,1.35) {\small\itshape Input $D$};
    \foreach \j in {-4,...,4} {
      \node[inner sep=0pt,font=\small] at (\j,.49) {$\j$};
      \draw[guide] (\j,.09) -- (\j,-7.49);
    }

    \draw[chain] (3,-.8) -- (2,-2.4) -- (1,-4) -- (0,-4.8)
                -- (-1,-4) -- (-2,-5.6) -- (-3,-6.4);

    \draw[segment] (2,-.8) -- (3,-.8);
    \draw[segment] (1,-1.6) -- (3,-1.6);
    \draw[segment] (-1,-2.4) -- (2,-2.4);
    \draw[segment] (-4,-3.2) -- (4,-3.2);
    \node[sign,text=black!55] at (4.10,-3.2) {$-$};
    \draw[segment] (-1,-4) -- (1,-4);
    \node[sign] at (1.14,-4.12) {$+$};
    \fill (0,-4.8) circle (1.45pt);
    \node[sign] at (.13,-4.94) {$-$};
    \draw[segment] (-2,-5.6) -- (1,-5.6);
    \draw[segment] (-3,-6.4) -- (-2,-6.4);
    \draw[segment] (-3,-7.2) -- (-1,-7.2);

    \foreach \x/\y in {3/-.8,2/-2.4,1/-4,0/-4.8,-1/-4,-2/-5.6,-3/-6.4}
      \fill[green!40!black] (\x,\y) circle (1.65pt);
  \end{scope}

  \draw[->,semithick] (4.80,-3.50) -- (6.60,-3.50);

  \begin{scope}[shift={(11,0)}]
    \node at (0,1.35) {\small\itshape First lift $\theta_{7}^{\down}(\pi)$};
    \foreach \j in {-4,...,4} {
      \node[inner sep=0pt,font=\small] at (\j,.49) {$\j$};
      \draw[guide] (\j,.09) -- (\j,-6.71);
    }

    \fill (2,-.8) circle (1.45pt);
    \draw[segment] (1,-1.6) -- (3,-1.6);
    \draw[segment] (-1,-2.4) -- (1,-2.4);
    \node[sign] at (1.13,-2.4) {$-$};

    \draw[segment] (-4,-3.2) -- (4,-3.2);
    \node[sign,text=black!55] at (4.10,-3.2) {$-$};

    \fill (0,-4) circle (1.45pt);
    \node[sign] at (.13,-4) {$+$};
    \draw[segment] (-1,-4.8) -- (1,-4.8);
    \node[sign] at (1.13,-4.8) {$-$};
    \fill (-2,-5.6) circle (1.45pt);
    \draw[segment] (-3,-6.4) -- (-1,-6.4);
  \end{scope}

\end{tikzpicture}
\end{center}
We found that $\theta_{7}^{\down}(\pi) = L([-3,-1]+[-2,-2];S_1^+ \oplus 2S_3^- \oplus S_9^-)$.

\bigskip

Let us recover this result using $\AD$ as in Theorem \ref{thm:ThetAZintro}:
\[
\begin{tikzcd}[row sep=2em]
  \pi = L([-3,-2]+[-3,-1]+[-2,1];S_1^-\oplus S_3^+\oplus S_9^-)
  \arrow[d, "\text{take } D_{\le 7}"]
  \\
  ([-3,-2]+[-3,-1]+[-2,1];S_1^-\oplus S_3^+)
  \arrow[d, "\AD"]
  \\
  ([-3,-3]+[-2,-1];S_1^+\oplus S_3^+\oplus S_5^-\oplus S_7^+)
  \arrow[d, "\text{remove } S_7^+"]
  \\
  ([-3,-3]+[-2,-1];S_1^+\oplus S_3^+\oplus S_5^-)
  \arrow[d, "\AD"]
  \\
  ([-3,-1] + [-2,-2]; S_1^-\oplus S_3^+\oplus S_3^+)
  \arrow[d, "\text{apply } \iota"]
  \\
  ([-3,-1] + [-2,-2]; S_1^+\oplus S_3^-\oplus S_3^-)
  \arrow[d, "\text{add } D-D_{\le 7}=S_9^-"]
  \\
  \theta_{7}^{\down}(\pi)=L([-3,-1] + [-2,-2]; S_1^+\oplus S_3^-\oplus S_3^-\oplus S_9^-)
\end{tikzcd}
\]  

The paper is organized as follows. In Section~\ref{sec:theta}, we recall the
basic properties of the local theta correspondence and fix our notation. In Section~\ref{sec:classRep}, we review the classification of irreducible representations of classical groups and introduce the parametrization by symmetric multisegments with signs. In Section~\ref{sec:combAlgo}, we reformulate the results of Atobe--Gan and Baki\'c--Hanzer in terms of chains
of segments, obtaining a combinatorial algorithm for computing first occurrence indices and theta lifts. In Section~\ref{sec:ThetAZ}, we relate this algorithm to the combinatorial involution $\AD$ and prove our main result (Theorem~\ref{thm:thetAZ}). Finally, in the appendix, we recall the definition of the algorithm $\AD$ in the case of good cuspidal lines.

\subsection*{AI Disclosure}
The original manuscript was written without the assistance of
artificial intelligence. During the revision process, we used
ChatGPT and Claude to help check the mathematical consistency of the paper
and improve the English. ChatGPT suggested us Remark \ref{rem:finiteHowe} and helped with its writing.

\subsection*{Acknowledgements}
We thank Marcela Hanzer and Chi-Heng Lo for several helpful
discussions.
A.~M\'inguez was partially supported by the Principal Investigator
project PAT-4832423 of the Austrian Science Fund (FWF), the Croatian
Science Foundation project HRZZ-IP-2022-10-4615, and the project
ATR2024-154613 funded by MICIU/AEI/10.13039/501100011033. T.~Lanard was partially supported by the ANR grant ANR-25-CE40-4664.

\section{Local theta correspondence}
\label{sec:theta}

Let $F$ be a nonarchimedean local field of characteristic 0 with absolute value $| \cdot |$. We fix a non-trivial additive character $\psi$ of $F$. Let $E$ be either a quadratic extension of $F$, or $F$ itself. We define a non-trivial additive character $\psi_E$ of $E$ by $\psi_E = \psi \circ \tr_{E/F}$. If $E \neq F$, we fix an element $\delta \in E^{\times}$ such that $\tr_{E/F}(\delta)= 0$, and set $\psi_2^E(x)=\psi(\tr_{E/F}(\delta x))$, for $x \in E$.

\bigskip

Fix $\epsilon = \pm 1$ and set 
\[
  \epsilon_0 =
  \begin{cases}
    0
      & \text{if } E \neq F,\\
    \epsilon
      & \text{if } E = F.
  \end{cases}
\]

Let
\begin{align*}
  W_n &= \text{a $(-\epsilon)$-Hermitian space of dimension $n$ over $E$},\\
  V_m &= \text{an $\epsilon$-Hermitian space of dimension $m$ over $E$}.
\end{align*}

We consider the isometry groups associated to the pair $(W_n, V_m)$. More precisely, we set:
\[
  G(W_n) =
  \begin{cases}
    \text{the metaplectic group } \operatorname{Mp}(W_n),
      & \text{if } E=F, \epsilon = +1 \text{ and } m \text{ is odd},\\
    \text{the isometry group of } W_n,
      & \text{otherwise.}
  \end{cases}
\]
We define $H(V_m)$ similarly by switching the roles of $W_n$ and $V_m$.

\bigskip

This means that depending on whether $E=F$ and the value of $\epsilon$, $G(W_n)$ (resp. $H(V_m)$), denotes the symplectic, orthogonal, metaplectic, or unitary group attached to the space $W_n$ (resp. $V_m$).  Throughout, if $G$ is a metaplectic group, $\Irr(G)$ denotes the set of isomorphism classes of irreducible genuine representations of $G$.

\bigskip

We fix a pair of characters $(\chi_V,\chi_W)$ of $E^{\times}$ as in \cite[§3.2]{GanIchino}. Let $\omega_{m,n}$ be the Weil representation of $G(W_n) \times H(V_m)$. Let $\pi \in \Irr(G(W_n))$. The maximal $\pi$-isotypic quotient of $\omega_{m,n}$ is of the form
$\pi  \otimes \Theta(\pi, V_m)$ for a certain smooth representation $\Theta(\pi, V_m)$ of $H(V_m)$, called the full theta lift of $\pi$. When the target Witt tower is fixed, we will denote it by $\Theta(\pi, m)$ or, by $\Theta_l(\pi)$, with $l = n+\epsilon_0-m$. If it is non-zero, the representation $\Theta(\pi, V_m)$ possesses a unique irreducible quotient, denoted $\theta(\pi, V_m)$, and called the small theta lift of $\pi$. We also use the notations $\theta(\pi, m)$ and $\theta_l(\pi)$.

Let
\[
  \kappa =
  \begin{cases}
    1,
      & \text{if } l\text{ is odd},\\
    2
      & \text{if } l\text{ is even.}
  \end{cases}
\]

For a Witt tower $\mathcal{V}=(V_m)$, the first occurrence index of $\pi$ is defined by
\[
    m_{\mathcal{V}}(\pi)=\min\{m\ge 0, \Theta(\pi, V_m) \neq 0\}.
\]

For each $\pi \in \Irr(G(W_n))$, we can associate two indices $m^{\pm}(\pi)$ in the following way. We refer to \cite[§ 2.10]{AtobeGan} for more details. 

If $E \neq F$ or $\epsilon = +1$, then the Witt towers can be organized into pairs $\mathcal{V}^+$ and $\mathcal{V}^-$. This gives us $m^{\pm}(\pi)$. If $E=F$ and $\epsilon = -1$, we define $m^{\pm}(\pi)$ in the following way. If $n$ is odd, then $m^{\pm}(\pi)=\min\{m(\pi') \text{ with } \pi' \in \{\pi,\det \otimes \pi\} \text{ such that } \pi'(-I_{W_n})=\pm id\}$. If $n$ is even, we define $m^+(\pi)=\min\{m(\pi),m(\det \otimes \pi)\}$ and $m^-(\pi)=\max\{m(\pi),m(\det \otimes \pi)\}$ (thus in this case $m^{+}(\pi) \le m^-(\pi)$).

In all the cases, we can define
\[
  m^{\down}(\pi)=\min\{m^+(\pi),m^-(\pi)\},
\]
\[
  m^{\up}(\pi)=\max\{m^+(\pi),m^-(\pi)\}.
\]

The conservation relation (proved in \cite{SunZhu}) states that
\[
  m^{\up}(\pi) + m^{\down}(\pi) = 2n + 2\epsilon_0 + 2.
\]

For $\diamondsuit \in \{\down,\up\}$, we define
\[
    l^{\diamondsuit}(\pi)=n+\epsilon_0-m^{\diamondsuit}(\pi).
\]
By the conservation relations $l^{\up}(\pi)=-l^{\down}(\pi)-2$. In the rest of the paper, we will write $l(\pi)=l^{\down}(\pi)$.

We denote the two families of lifts with first occurrence indices $m^{\down}(\pi)$ and $m^{\up}(\pi)$ by $\theta^{\down}_l(\pi)$ and $\theta^{\up}_l(\pi)$. When $G(W_n)=\Oo(W_n)$, the two families are obtained by lifting $\pi$ and $\pi\otimes\det$ along the same Witt tower of symplectic spaces. We write $\pi^{\down}$ (resp. $\pi^{\up}$) for the element of $\{\pi,\pi\otimes\det\}$ whose first occurrence index is $m^{\down}(\pi)$ (resp. $m^{\up}(\pi)$), so that $\theta^{\diamondsuit}_l(\pi)=\theta_l(\pi^{\diamondsuit})$ for $\diamondsuit\in\{\down,\up\}$. When $m^{\down}(\pi)=m^{\up}(\pi)$ we set $\pi^{\down}=\pi$ and $\pi^{\up}=\pi\otimes\det$.
\section{Classification of irreducible representations}
\label{sec:classRep}

In this section, we recall the classification of irreducible representations of general linear and classical groups and explain how to encode Langlands data in terms of symmetric multisegments with signs.

\subsection{The Zelevinsky classification}
We recall in this section the classification of irreducible representations of $\GL_n(E)$.

\bigskip

We define $\Irr^\GL \coloneqq \bigcup_{n \geq 0} \Irr(\GL_n(E))$, and let $\Cusp^\GL \subset \Irr^\GL$ denote the subset of supercuspidal representations. 

Let $d_1, \dots, d_r$ be positive integers, and for each $1 \leq i \leq r$, let $\tau_i \in \Rep(\GL_{d_i}(E))$. The normalized parabolically induced representation is customarily denoted by
\[
\tau_1 \times \dots \times \tau_r \coloneqq \Ind_{P}^{\GL_{d_1 + \dots + d_r}(E)} (\tau_1 \boxtimes \dots \boxtimes \tau_r).
\]

Let $\pi \in \Irr^\GL$. We denote by $\pi^{\vee}$ its contragredient. When $E \neq F$, we denote by ${}^{c}\pi$ the Galois conjugate of $\pi$. To unify notations we define $\pi^*$ by

\[
  \pi^* =
  \begin{cases}
    {}^{c}\pi^{\vee}
      & \text{if } E \neq F,\\
    \pi^{\vee}
      & \text{otherwise.}
  \end{cases}
\]

\bigskip

The equivalence relation on \( \Cusp^\GL \) generated by \( \rho \sim \rho |\cdot| \) partitions \( \Cusp^\GL \) into equivalence classes, each of which is called a \emph{supercuspidal line}. The supercuspidal line containing \( \rho \in \Cusp^\GL \) is thus given by  
\[
\Z_\rho := \{\rho |\cdot|^n : n \in \Z\}.
\]

\bigskip

A \emph{segment} $\Delta$ is a finite, non-empty subset of $\Cusp^\GL$ of the form
\begin{equation}
\Delta = \{\rho |\cdot|^x, \rho |\cdot|^{x+1}, \dots, \rho |\cdot|^y\},
\end{equation}
where $\rho \in \Cusp^\GL$, and $x, y \in \R$ with $x - y \in \Z$ and $x \leq y$. We denote such a segment by $\left[x,y\right]_\rho$. Thus, $\left[x,y\right]_\rho = \left[x',y'\right]_{\rho'}$ if and only if $\rho|\cdot|^x = \rho'|\cdot|^{x'}$ and $\rho|\cdot|^y = \rho'|\cdot|^{y'}$. Hence, one can assume, when needed, that $\rho$ is unitary.

We denote by $\Seg$ the set of all segments. Let $\rho \in \Cusp^\GL$ be unitary. We denote by $b(\left[x,y\right]_\rho)=x$ the beginning of the segment $\left[x,y\right]_\rho$ and by $e(\left[x,y\right]_\rho)=y$ its end. If $\Delta =\left[x,y\right]_\rho$, we call $\frac{x+y}{2}\in \R$ the \emph{center} of $\Delta$ and denote it $c(\Delta)$.
We denote by $\Seg^{>0}$ (\resp $\Seg^{0}$ or $\Seg^{<0}$) the subset of $\Seg$ composed of segments $\Delta$ such that $c(\Delta)>0$ (\resp $c(\Delta)=0$ or $c(\Delta)<0$). We say that $\Delta$ is a \emph{centered} segment if $c(\Delta)=0$.

We define the following operations on a segment $\Delta = [x, y]_\rho$:
\begin{align*}
\Delta^-    &= [x, y - 1]_\rho,\quad {}^-\Delta = [x + 1, y]_\rho, \\
\Delta^+    &= [x, y + 1]_\rho,\quad {}^+\Delta = [x - 1, y]_\rho,\\
\Delta^* &= [-y, -x]_{\rho^*}.
\end{align*} 
By convention, both $\Delta^-$ and ${}^-\Delta$ are empty if $\Delta = [x,x]_\rho$.

\bigskip

For any segment $\Delta = \left[x,y\right]_\rho$, we define:
\begin{eqnarray*}
Z(\Delta) & = & \soc(\rho|\cdot|^x \times \rho|\cdot|^{x+1} \times \dots \times \rho|\cdot|^y), \\
L(\Delta) & = &  \soc(\rho|\cdot|^y \times \rho|\cdot|^{y-1} \times \dots \times \rho|\cdot|^x).
\end{eqnarray*}

Zelevinsky proved that $Z(\Delta)$ and $L(\Delta)$ are irreducible representations. Moreover, $L(\Delta)$ is an essentially discrete series representation, and all essentially discrete series representations are of this form \cite[Theorem 9.3]{Zelevinsky1980}. For the empty segment, we set $Z(\emptyset)=L(\emptyset)=\mathbf{1}$, the trivial representation of $\GL_0(E)$.

\bigskip

The irreducible representations of $\GL_n(E)$ are classified by multisegments. Given a set $\X$, write $\NN(\X)$ for the commutative semigroup of maps from $\X$ to $\NN$ with finite support.

A \textit{multisegment} is a multiset of segments, that is, an element in $\Mult := \NN(\Seg)$. We will see a multisegment $\m$ as a finite sum $\m=\Delta_1+ \dots + \Delta_N$, with $\Delta_i \in \Seg$. We denote the multiplicity of a segment $\Delta$ in $\m$ by $m_{\m}(\Delta)$. By linearity one extends the definition of $*$ from segments to multisegments.
 If $\m=\Delta_1+ \dots + \Delta_N \in \Mult$, we define the support of $\m$ to be $\cup\Delta_i\subset\Cusp^\GL$. We say $\m$  is positive (\resp negative) if $c(\Delta_i)>0$ (\resp $c(\Delta_i)<0$), for all $1\leq i \leq N$.
 We denote by $\Mult^{\clubsuit}$ the subset of $\Mult$ made of segments in $\Seg^{\clubsuit}$ where $\clubsuit$ is one of the following symbols: ${>0}$, $0$ or $<0$.

Let $\m=\Delta_1+ \dots + \Delta_N$ be a multisegment with $c(\Delta_1) \geq c(\Delta_2) \geq \dots \geq  c(\Delta_N)$. We define
\[
\tilde{\lambda}(\m) = L(\Delta_N) \times \cdots \times L(\Delta_2) \times L(\Delta_1).
\]

Zelevinsky showed that $\tilde{\lambda}(\m)$ has irreducible socle occurring with multiplicity one, and that, up to isomorphism, it does not depend on the ordering of $\m$. Furthermore, if one defines
\[
L(\m) : = \soc(\tilde{\lambda}(\m)) \in \Irr^\GL,
\]
the map $\Mult \to \Irr^\GL$ given by 
\begin{equation} \label{eq:class}
\m \mapsto L(\m)
\end{equation}
is a bijection, providing a classification of the set $\Irr^\GL$ in terms of multisegments.

\subsection{Representation theory of classical groups} 
We define  
\[
\Irr^G \coloneqq \bigcup_{n \geq 0} \Irr(G(W_n))
\]  
where the union is taken over groups of the fixed type.

Let $P$ be a standard parabolic subgroup of $G(W_n)$ with a Levi subgroup isomorphic to $\GL_{d_1}(E) \times \dots \times \GL_{d_r}(E) \times G(W_{n_0})$ (here $n = n_0 + 2 \sum_{i=1}^r d_i$). Let $\pi \in \Rep(G(W_{n_0}))$ and $\tau_i \in \Rep(\GL_{d_i}(E))$ for $1 \leq i \leq r$. 
We denote the normalized parabolically induced representation by
\[
\tau_1 \times \dots \times \tau_r \rtimes \pi 
\coloneqq 
\Ind_{P}^{G(W_n)}(\tau_1 \boxtimes \dots \boxtimes \tau_r \boxtimes \pi).
\]
When $G(W_n)= \Mp(W_n)$ is a metaplectic group, we will follow the convention of \cite[§ 2.2–2.5]{GanSavin} for the normalized parabolic induction.

\bigskip

Let $\m = \Delta_1 + \dots + \Delta_r$ be a negative multisegment, and let $\pi_\temp \in \Irr^G$ be tempered. 
A parabolically induced representation of the form
\[
\tilde{\lambda}(\m) \rtimes \pi_\temp 
\]
is called a \emph{standard module}.

The Langlands classification asserts that any standard module has an irreducible socle, 
and that any irreducible representation $\pi  \in \Irr^G$ is the unique irreducible subrepresentation (Langlands subrepresentation) of a standard module $\tilde{\lambda}(\m) \rtimes \pi_\temp$, which is unique up to isomorphism. In this case, we write $\pi = L(\Delta_1 + \dots + \Delta_r; \pi_\temp)$.
For more details, see \cite{K}.

\subsection{The local Langlands classification}

In this section we quickly recall the local Langlands classification. For more details we refer to \cite[Appendix B]{AtobeGan}.

\bigskip

Let $W_E$ denote the Weil group of $E$ and $WD_E := W_E \times \SL_2(\C)$ the Weil–Deligne group of $E$. The set of Langlands parameters of $G(W_n)$ is denoted by $\Phi(G(W_n))$ and is the set of equivalence classes of representations of $WD_E$ as follows:

\[
    \left\{
    \begin{array}{ll}
        \Phi(\Oo(W_n))=\{\phi:WD_F \to \Sp_{n-1}(\C)\}/{\sim} ,      & \text{if } n \text{ is odd,} \\
        \Phi(\Oo(W_n))=\{\phi:WD_F \to \Oo_{n}(\C)\ |\ \det(\phi)=\chi_W\}/{\sim} ,      & \text{if } n \text{ is even,} \\
        \Phi(\Sp(W_n))=\{\phi:WD_F \to \SO_{n+1}(\C)\}/{\sim} ,      &  \\
        \Phi(\Mp(W_n))=\{\phi:WD_F \to \Sp_{n}(\C)\}/{\sim}.   &  
    \end{array}
    \right.
\]

For $\U_n$, we define $\Phi(\U_n)$ as the set of equivalence classes of conjugate self-dual representations of $WD_E$ of dimension $n$ and sign $(-1)^{n-1}$.

A parameter $\phi \in \Phi(G(W_n))$ is said to be tempered if $\phi(W_E)$ is bounded, and we denote by $\Phi_{\mathrm{temp}}(G(W_n))$ the subset of equivalence classes of tempered parameters.

For $\phi \in \Phi(G(W_n))$ and $\psi'$ a non-trivial additive
character of $E$, we denote by $\varepsilon(s,\phi,\psi')$ the $\varepsilon$-factor associated to $\phi$. The root number $\varepsilon(\frac{1}{2},\phi,\psi')$ is also denoted by $\varepsilon(\phi)$ or $\varepsilon(\phi,\psi')$.

Any irreducible representation of $W_E \times \SL_2(\C)$ has the form $\rho \boxtimes S_a$, where  $\rho$ is an irreducible representation of $W_E$ and $S_a$ is the unique irreducible algebraic representation of $\SL_2(\C)$ of dimension $a$. For a given $L$-parameter $\phi$, the multiplicity of $\rho \boxtimes S_a$ in $\phi$ is denoted by $m_\phi(\rho \boxtimes S_a)$.

Each $\phi \in \Phi(G(W_n))$ can be expressed as a direct sum:
\begin{equation}\label{eq:deco}
\phi = \bigoplus_{i=1}^{r} m_i\phi_i \oplus \phi' \oplus 
\phi^{\prime *},
\end{equation}
where $\phi_1, \dots, \phi_r$ are distinct irreducible representations of $WD_E$ of the same type as $\phi$, $m_i = m_{\phi}(\phi_i)$ and $\phi'$ is a sum of irreducible representations that are not of the same type as $\phi$. We then define the \emph{enhanced component group} $\AA_\phi$ as
\[
\AA_\phi \coloneqq \bigoplus_{i=1}^{r} (\Z/2\Z) \alpha_{\phi_i}.
\]
Thus, $\AA_\phi$ is a free $\Z/2\Z$-module of rank $r$, with a basis $\{\alpha_{\phi_i}\}$ corresponding to the irreducible components $\{\phi_i\}$. The element 
\[
z_\phi \coloneqq \sum_{i=1}^{r} m_i\alpha_{\phi_i}
\]
is called the \emph{central element} of $\AA_\phi$. 

There is a homomorphism
\[
    \det : \AA_\phi \to \ZZ / 2\ZZ,\ \sum_{i=1}^r \varepsilon_i \alpha_{\phi_i} \mapsto \sum_{i=1}^r \varepsilon_i \dim(\phi_i) \pmod{2},
\]
where $\varepsilon_i \in \{0,1\} = \ZZ / 2\ZZ$.

\bigskip

The local Langlands correspondence, stated as in \cite[Desideratum 3.1]{AtobeGan}, gives us the following theorem.

\begin{thm}[{\cite{GanSavin,Arthur,Mok,KMSW,ChenZou,ChenZou2,Ishimoto}}]
    \label{thm:Lang}
\begin{enumerate}
\item There exists a partition
\[
    \bigsqcup_{W_n^{\bullet}} \Irr(G(W_n^{\bullet})) = \bigsqcup_{\phi \in \Phi(G(W_n))} \Pi_{\phi} 
\]
where $W_n^{\bullet}$ runs over all companion spaces of $W_n$. We call $\Pi_{\phi}$ the L-packet of $\phi$.
\item $\pi \in \Irr(G(W_n^{\bullet}))$ is tempered if and only if $\pi$ belongs to $\Pi_{\phi}$ for tempered $\phi$.
\item There exists a map
\[
    \Sigma : \Pi_{\phi} \to \widehat{\AA_\phi},
\]
which satisfies certain character identities. Here, we denote by $\widehat{\AA_\phi}$ the Pontryagin dual of $\AA_\phi$.
\item The map $\Sigma$ is surjective unless $G(W_n)=\Sp(W_n)$ is a symplectic group. In this case, the image of $\Sigma$ is given by
\[
    \{\eta \in \widehat{\AA_\phi} \ | \ \eta(z_\phi)=1\}.
\]
\item The map $\Sigma$ is injective unless $G(W_n)=\Oo(W_n)$, $n$ odd, is an odd orthogonal group. In this case, each fiber of this map is of the form
\[
    \{\pi, \pi \otimes \det\}.
\]
Hence the map
\[
    \Pi_{\phi} \to \widehat{\AA_\phi} \times \{\pm 1\}, \ \pi \mapsto (\Sigma(\pi),\omega_{\pi}(-1))
\]
is bijective, where $\omega_{\pi}$ is the central character of $\pi$.
\item Suppose that $W_n^-$ exists. Then $\pi \in \Pi_{\phi}$ is a representation of $G(W_n^-)$ if and only if $\Sigma(\pi)(z_{\phi})=-1$.
\end{enumerate}
\end{thm}

Therefore, unless $G(W_n)=\Oo(W_n)$ is an odd orthogonal group, $\pi \in \Irr(G(W_n^{\bullet}))$ is parametrized by $\phi,\eta$, where $\phi \in \Phi(G(W_n))$ and $\eta \in \widehat{\AA_\phi}$. We write $\pi = \pi(\phi, \eta)$. If $G(W_n)=\Oo(W_n)$ is an odd orthogonal group, $\pi \in \Irr(G(W_n^{\bullet}))$ is parametrized by $\phi,\eta, \nu$, where $\phi \in \Phi(G(W_n))$, $\eta \in \widehat{\AA_\phi}$ and $\nu \in \{\pm 1\}$. We write $\pi = \pi(\phi, \eta, \nu)$.

\subsection{Local Langlands data} 

By the Langlands subrepresentation theorem, any irreducible representation $\pi \in \Irr(G(W_n))$ is classified by a negative multisegment $\n$ and a tempered representation $\pi_{\mathrm{temp}}\in \Irr(G(W_{n_0}))$. By the local Langlands correspondence, $\pi_{\mathrm{temp}}$ is classified by $(\phi,\eta)$ or $(\phi,\eta,\nu)$. Thus any irreducible representation of $G(W_n)$ is classified by a triplet $(\n,\phi,\eta)$ (resp. a quadruplet $(\n,\phi,\eta,\nu)$ if $G(W_n)=\Oo(W_n)$ with $n$ odd), and we write $\pi = L(\n; \phi, \eta)$ (resp. $\pi = L(\n; \phi, \eta,\nu)$). We denote by $\Data(G(W_n))$ the set of the triplets $(\n,\phi,\eta)$ (resp. quadruplet $(\n,\phi,\eta,\nu)$ if $G(W_n)=\Oo(W_n)$ with $n$ odd). This gives us an injective map
\[
  \Irr(G(W_n)) \hookrightarrow \Data(G(W_n)).
\]
For a more detailed account of this parametrization in the
case of symplectic and split odd special orthogonal groups,
we refer to \cite[\S\S 4.2--4.4]{lanardminguez2025}.

\subsection{Symmetrization}
\label{sec:symmetrization}

The algorithm of \cite{lanardminguez2025} uses a symmetric version of the local Langlands data called symmetrical Langlands data. These data will play a key role here to express the theta correspondence.

\bigskip

A centered segment with a sign is a pair $(\Delta,\eta)$ where $\Delta \in \Seg^{0}$ and $\eta \in \{-1,1\}$. Let $\Mult^\varepsilon$ be the set of multisets of centered segments with signs and non centered segments, that is formally $\Mult^\varepsilon$ is the set of functions $\Seg^{< 0} \cup \Seg^{>0} \cup (\Seg^{0} \times \{-1,1\}) \to \NN$, with finite support. For $\mathfrak{s} \in \Mult^\varepsilon$, we call the underlying multisegment of $\mathfrak{s}$ the multisegment of $\Mult$ obtained by forgetting all the signs. We will usually write $\mathfrak{s} \in \Mult^\varepsilon$ as $\mathfrak{s}=(\m,\eta)$, where $\m \in \Mult$ is the underlying multisegment of $\mathfrak{s}$ and, if $\Delta_i \in \m^0$, $\eta(\Delta_i) \in \{-1,1\}$ is the sign of $\Delta_i$.

Let $\Symm \subseteq \Mult$ be the set of symmetrical multisegments, that is $\Symm = \{ \m \in \Mult, \m^{*}=\m\}$. We also define $\Symm^{\varepsilon} \subseteq \Mult^\varepsilon$ to be the subset of multisegments with signs of elements whose underlying multisegment is in $\Symm$, and such that two equal centered segments share the same sign.

\bigskip

We have a natural transfer map

\[
  \trans : \Data(G(W_n)) \to \Symm^{\varepsilon}
\]
defined as follows.
Let $(\n; \phi, \eta) \in \Data(G(W_n))$. Then $\trans(\n; \phi, \eta)=(\m,\eta)$ where
\[
  \m := \sum_{\Delta \in \n} m_{\n}(\Delta){(\Delta + \Delta^{*})} + \sum_{\rho \boxtimes S_a \in \phi} m_{\phi}(\rho \boxtimes S_a)\left[\frac{-a+1}{2},\frac{a-1}{2}\right]_\rho
\]
and if $\rho \boxtimes S_a \in \phi$ then
\[
  \eta (\left[\frac{-a+1}{2},\frac{a-1}{2}\right]_\rho):= 
  \begin{cases}
        \eta(\rho \boxtimes S_a) & \text{if } \rho \boxtimes S_a \text{ is of the same type as } \phi \\
        1 & \text{otherwise}.
    \end{cases}
\]

Consequently, for every irreducible representation \(\pi \in \Irr(G(W_n))\) there is a unique element
\((\m,\eta) \in \Symm^{\varepsilon}\) image of $(\n,\phi,\eta)$ such that \(\pi \simeq L(\n,\phi,\eta)\) (or \(\pi \simeq L(\n,\phi,\eta, \nu)\) when $G(W_n)$ is an odd orthogonal group). We call \((\m,\eta)\) the \emph{symmetrical Langlands data} of \(\pi\) and write \(\pi = L(\m,\eta)\) (or \(\pi = L(\m,\eta,\nu)\) for odd orthogonal groups). 

\begin{rem}
  \label{rem:det}
  Let $G(W_n)=\Oo(W_n)$ with $n$ even and $\pi=L(\m,\eta)$. Then $\pi\otimes\det=L(\m,\eta^{\det})$, where $\eta^{\det}$ is obtained from $\eta$ by changing the sign of every centered segment $[-\frac{d-1}{2},\frac{d-1}{2}]_{\rho}$ carrying a sign such that $d\dim(\rho)$ is odd \cite[Prop. 8.8 and Prop. 10.1]{ChenZou}. In particular, all the signs on the line $\Z_{\chi_V}$ change (recall that $\chi_V=1$ and $\kappa=1$ for these groups), and $l(\pi\otimes\det)=l(\pi)$.
\end{rem}

\subsection{The set $\USymm^{\varepsilon}$ and the order $\preceq$}
\label{sec:labelseg}
The algorithm of \cite{lanardminguez2025} uses a fine order that distinguishes between the centered segments of $\Symm^{\varepsilon}$. To do that, we need to introduce a new set called $\USymm^{\varepsilon}$. We recall here its definition.

\bigskip

Let $\USeg$ be the set of labeled pairs $(\Delta, \clubsuit)$, where $\Delta \in \Seg$ and $\clubsuit$ satisfies the following conditions:
\begin{itemize}
\item If $c(\Delta) > 0$, then $\clubsuit$ is equal to $\ge 0$;
\item If $c(\Delta) < 0$, then $\clubsuit$ is equal to $\le 0$.
\end{itemize}

We denote by $\Seg^{\clubsuit}$ the set of labeled pair with the corresponding label $\clubsuit$. In the case $c(\Delta) = 0$, then $\clubsuit$ can be any of the three values. So only centered segments ($c(\Delta) = 0$) carry a nontrivial choice of label; in all other cases the label is determined uniquely and may be omitted. In those cases, we will simply write $\Delta$ instead of $(\Delta, \clubsuit)$. For centered segments, we usually indicate the label by a superscript $\Delta^{\clubsuit}$, \textit{e.g.}, $[-a, a]_{\rho}^{\ge 0}$, $[-a, a]_{\rho}^{=0}$, or $[-a, a]_{\rho}^{\le 0}$ with $\rho$ unitary.

There is a natural involution $\gamma$ on $\USeg$ defined by $\gamma(\Delta, \clubsuit) = (\Delta^*, \gamma(\clubsuit))$ where $\gamma$ exchanges $\ge 0$ and $\le 0$ and fixes ${=0}$. This involution naturally extends to multisets. Let $\USymm$ denote the multisets in $\USeg$ that are symmetric under the involution, i.e., those satisfying $\gamma(\m) = \m$.

\bigskip

There is a natural surjection
\[
  p : \USymm \twoheadrightarrow \Symm
\]
which forgets the labels. This projection has a section
\[
  s : \Symm \to \USymm
\]
where $s(\m)$ equals
\[
\sum_{\Delta \in \m, c(\Delta) \neq 0} m_{\m}(\Delta) \Delta + \sum_{\Delta \in \m, c(\Delta) = 0}  \left\lfloor \frac{m_{\m}(\Delta)}{2} \right\rfloor \Delta^{\le 0}+ \left\lfloor \frac{m_{\m}(\Delta)}{2} \right\rfloor \Delta^{\ge 0}+  \left(m_{\m}(\Delta) -2 \left\lfloor \frac{m_{\m}(\Delta)}{2} \right\rfloor\right) \Delta^{=0}.
\]

We define an order relation $\prec$ on the segments of $\USeg$ supported in $\Z_\rho$ in the following way. Let $\Delta_1,\Delta_2 \in \Seg$. 
\begin{itemize}
  \item $(\Delta_1,\le 0) \prec (\Delta_2,= 0)$.
  \item $(\Delta_1,= 0) \prec (\Delta_2,\ge 0)$.
  \item If $\clubsuit$ is $\ge 0$ or $\le 0$, then $\Delta_1^{\clubsuit} \preceq \Delta_2^{\clubsuit}$ if and only if either $b(\Delta_1)<b(\Delta_2)$ or $b(\Delta_1)=b(\Delta_2)$ and $e(\Delta_1) \ge e(\Delta_2)$.
  \item If $\clubsuit$ is $= 0$, then $\Delta_1^{\clubsuit} \preceq \Delta_2^{\clubsuit}$ if and only if $e(\Delta_1) \le e(\Delta_2)$.
\end{itemize}
The transitive closure of these relations defines an order on $\USeg$.

Finally, we add signs to centered segments. Let $\USymm^{\varepsilon}$ be the set of pairs $(\m,\eta)$
with $\m \in \USymm$ and $\eta: \{ \Delta \in \m, c(\Delta)=0 \}  \to \{-1,1\}$. The order $\prec$ on $\USymm$ extends naturally to an order on $\USymm^{\varepsilon}$. The maps $p$ and $s$ give maps (fixing $\eta$) $p : \USymm^{\varepsilon} \to \Symm^{\varepsilon}$ and $s : \Symm^{\varepsilon} \to \USymm^{\varepsilon}$.

\section{A combinatorial algorithm}
\label{sec:combAlgo}

In this section, we introduce the notion of chains of segments in symmetric multisegments with signs. Using these chains, we reformulate the results of Atobe--Gan and Baki\'c--Hanzer to obtain a combinatorial algorithm for computing first occurrence indices and theta lifts in both Witt towers.

\subsection{Chains}
\label{sec:chains}
We first define chains of segments and explain how to construct minimal and maximal chains. We then introduce two operations on symmetric multisegments with signs, associated with such chains, which will be used to compute theta lifts in the going-down and going-up towers, respectively.

\begin{defi}
Let $\rho \in \Cusp^{\GL}$. We call a \emph{chain} in $\USymm^{\varepsilon}$ supported on $\Z_{\rho}$ a decreasing sequence of segments $\Delta_1 \succ \cdots \succ \Delta_r$ such that
\begin{enumerate}
    \item For $1 \le i \le r$, $\Delta_i$ is supported on $\Z_{\rho}$;
    \item For $1 \le i \le r-1$, $e(\Delta_i)=e(\Delta_{i+1})+1$;
    \item For $1 \le i \le r-1$, if $c(\Delta_i)=c(\Delta_{i+1})=0$ then $\eta(\Delta_i)=-\eta(\Delta_{i+1})$.
\end{enumerate}
\end{defi}

\begin{defi}
Let $\mathcal{P}$ be a condition on chains. We say that a chain $\Delta_1 \succ \cdots \succ \Delta_r$ supported on $\Z_{\rho}$ and satisfying $\mathcal{P}$ is \emph{maximal} (resp. \emph{minimal}) if, for every
chain $\Delta'_1 \succ \cdots \succ \Delta'_r$ supported on $\Z_{\rho}$ and satisfying $\mathcal{P}$, with $e(\Delta'_1)=e(\Delta_1)$, we have
\[
    \Delta'_i \preceq \Delta_i
    \quad \text{(resp. } \Delta'_i \succeq \Delta_i\text{)}
\]
for every $1 \leq i \leq r$.
\end{defi}

For a representation $\pi \in \Irr(G(W_n))$, we will call a chain in $\pi$ a chain in $s(\m,\eta) \in \USymm^{\varepsilon}$ for $\pi = L(\m,\eta)$.

For a character $\chi$, we define $\delta(\chi=1)=1$ if $\chi=1$ and $-1$ otherwise. Let 
\[
    A_1 := \{[0,0]_{\chi_V}^{\ge 0}, [0,0]_{\chi_V}^{= 0}\}
\]
(with no condition on the sign of $[0,0]_{\chi_V}$), and
\[
   A_2 := \{[1/2,1/2]_{\chi_V}, [-1/2,1/2]_{\chi_V}^{\ge 0},[-1/2,1/2]_{\chi_V}^{= 0}\}.
\]
with
\[
    \eta([-1/2,1/2]_{\chi_V}^{\clubsuit}) =
    \begin{cases}
        \epsilon\,\delta(\chi_V = 1) & \text{if } E=F,\ m \not\equiv n \pmod{2}, \\
        -1 & \text{if } E\neq F,\ m \equiv n \pmod{2},
    \end{cases}
\]
for both $\clubsuit \in \{\ge 0, = 0\}$.

We will be interested in chains ending in $A_{\kappa}$ (we recall that $\kappa \in \{1,2\}$ is defined by $\kappa \equiv l \pmod{2}$). Computing such chains is very easy as shown by the following remark.

\begin{rem} \label{rem:algoChains}
  We can give explicit algorithms to compute chains of maximal length, minimal and maximal chains. Let $\pi = L(\m,\eta)$ and $(\s,\eta)=s(\m,\eta) \in \USymm^{\varepsilon}$. Let $\rho = |\cdot|^{\frac{\kappa -1}{2}}\chi_V$.

  \begin{enumerate}
    \item We can construct a chain of maximal length ending in $A_{\kappa}$, which is also a minimal chain, by the following process. We construct inductively a sequence $\Delta'_1 \prec \cdots \prec \Delta'_r$ in the following way.
\begin{enumerate}
    \item If $A_{\kappa} \cap \s =\emptyset$ return the empty chain.
    \item Otherwise, take $\Delta'_1=\min (A_{\kappa} \cap \s) \neq \emptyset$.
    \item If $\Delta'_i$ is constructed, take, if it exists, $\Delta'_{i+1}$ to be the smallest segment (for $\preceq$) supported on $\Z_{\rho}$ such that $\Delta'_{i+1} \succ \Delta'_i$, $e(\Delta'_{i+1})=e(\Delta'_{i})+1$ and if $c(\Delta'_{i+1})=c(\Delta'_{i})=0$ then $\eta(\Delta'_{i+1})=-\eta(\Delta'_{i})$. We stop when no such segments exists.
\end{enumerate}
Then $\Delta_i=\Delta'_{r+1-i}$ is the wanted chain.

\item Let $e \in (1/2)\Z$. If it exists, a maximal chain $\Delta_1 \succ \cdots \succ \Delta_r$ with $e(\Delta_1)=e$ and $\Delta_r \in A_{\kappa}$ can be obtained by the following algorithm.
\begin{enumerate}
    \item  Take $\Delta_1$ the biggest segment ending in $e$.
    \item If $\Delta_i$ is constructed, take $\Delta_{i+1}$ to be the biggest segment supported on $\Z_{\rho}$ such that $\Delta_{i+1} \prec \Delta_i$, $e(\Delta_{i+1})=e(\Delta_{i})-1$ and if $c(\Delta_{i+1})=c(\Delta_{i})=0$ then $\eta(\Delta_{i+1})=-\eta(\Delta_{i})$. We stop when $\Delta_{i+1} \in A_{\kappa}$.
\end{enumerate}
\end{enumerate}
\end{rem}

Let $D=(\m,\eta) \in \Symm^{\varepsilon}$ and $\Delta=(\Delta_i)_{1 \le i \le r}$ be a chain in $s(\m,\eta)$ such that $\Delta_r \in A_{\kappa}$. We define two new symmetric multisegments $\Gamma^{\down}(D,\Delta)$ and $\Gamma^{\up}(D,\Delta)$ in the following way.

Let us start with $\Gamma^{\down}(D,\Delta)=(\m^d,\eta^d)$. We define

\[
    \m^d = \m +  \sum_{\substack{i=1 \\ c(\Delta_i) > 0}}^r (\Delta_i^{-} - \Delta_i + {}^{-}\Delta_i^{*} - \Delta_i^{*}) + \sum_{\substack{i=1 \\ c(\Delta_i) = 0}}^r ({}^{-}\Delta_i^{-} - \Delta_i )
\]

If $\Delta_r=[1/2,1/2]_{\chi_V}$ no centered segments are created or deleted. We define $\eta^d=\eta$. Otherwise, let $i_0 \in \{1,\cdots,r\}$ be the smallest integer such that $c(\Delta_{i_0})=0$. If $i_0>1$ and $c(\Delta_{i_0-1})=1/2$, set $a=e(\Delta_{i_0})$, otherwise, set $a=e(\Delta_{i_0})-1$. The number $a$ is defined so that the ``new'' centered segments created by $\Delta$ are the $[-x,x]_{\chi_V}$ for $x\le a$ with $a-x \in \NN$. Then 

\[
  \eta^d([-x,x]_{\rho}) =
  \begin{cases}
    -\eta([-x,x]_{\rho})
      & \text{if } \rho = \chi_V,\ x\le a,\ a-x \in \NN,\\
    \eta([-x,x]_{\rho})
      & \text{otherwise.}
  \end{cases}
\]

Now, let us define $\Gamma^{\up}(D,\Delta)=(\m^u,\eta^u)$. We only need to define it when $r>0$ or $\kappa=2$. Then

\[
    \m^u = \m + [-\frac{\kappa -1}{2},\frac{\kappa -1}{2}]_{\chi_V} + \sum_{\substack{i=1 \\ \Delta_i \in \mathcal{S}^{\ge 0}}}^r (\Delta_i^{+} - \Delta_i + {}^{+}\Delta_i^{*} - \Delta_i^{*}) + \sum_{\substack{i=1 \\ \Delta_i \in \mathcal{S}^{= 0}}}^r ({}^{+}\Delta_i^{+} - \Delta_i )
\]

\begin{rem}
    Note that in $\Gamma^{\down}(D,\Delta)$ all the centered segments $\Delta$ are transformed into ${}^{-}\Delta^{-}$ whereas in $\Gamma^{\up}(D,\Delta)$ they are transformed in ${}^{+}\Delta^{+}$ or a pair is transformed into ${}^{+}\Delta + \Delta^{+}$ depending on whether its label is $=0$ or $\ge 0$.
\end{rem}

For the signs, if some $\Delta_i$ has label $=0$, let $i_0 \in \{1,\cdots,r\}$ be the smallest integer such that $\Delta_{i_0} \in \mathcal{S}^{= 0}$ and set $a=e(\Delta_{i_0})+1$. Otherwise, that is, if $r=0$ or if $\Delta_r \notin \mathcal{S}^{= 0}$, set $a=\frac{\kappa-1}{2}$, so that the fourth line below is empty.
\[
  \eta^u([-x,x]_{\rho}) =
  \begin{cases}
    -\eta([0,0]_{\chi_V})
      & \text{if } \kappa=1,\ [-x,x]_{\rho}=[0,0]_{\chi_V}\\
    -\epsilon \delta(\chi_V = 1)
      & \text{if } \kappa=2,\ E=F,\ [-x,x]_{\rho}=[-\frac{1}{2},\frac{1}{2}]_{\chi_V}\\
      1
      & \text{if } \kappa=2,\ E \neq F,\ [-x,x]_{\rho}=[-\frac{1}{2},\frac{1}{2}]_{\chi_V}\\
    \eta([-x+1,x-1]_{\chi_V})
      & \text{if } \rho=\chi_V,\ x>\frac{1}{2},\ x \le a,\ a-x \in \NN,\\
    \eta([-x,x]_{\rho})
      & \text{otherwise.}
  \end{cases}
\]

\begin{rem} The transformation $\Gamma^{\down}(D,\Delta)$, is a particular case, when $\Delta_r \in A_{\kappa}$, of a general process described in \cite[§ 5.3.2.]{lanardminguez2025}. Note that \cite{lanardminguez2025} only considers symplectic and odd orthogonal groups but the general definition is expected to extend to all the groups considered here. We recall this process in the setting of this paper in Appendix \ref{sec:algogood}. In \cite{lanardminguez2025}, this process is called $\#$ and all the signs are inverted. For $\Gamma^{\up}(D,\Delta)$, the general process is described in  \cite[§ 4.4.]{bonnel} and is called $\mathrm{CT}_{\mathfrak{s}}$ (the signs are also inverted).
\end{rem}

We will also need to add points to the data $D$. Thus for two integers $k_1,k_2 \in \NN^{*}$ we define 
\[
    \Lambda_{k_1}^{k_2} := \sum_{k=k_1}^{k_2} \left( [k-\frac{\kappa-1}{2},k-\frac{\kappa-1}{2}]_{\chi_V}+[-k+\frac{\kappa-1}{2},-k+\frac{\kappa-1}{2}]_{\chi_V} \right).
\]

Let $\rho \in \Cusp^{GL}$ and $d \in \NN^*$. Let $\sigma:=\rho \boxtimes S_d$ be of the same type as $\phi$ and $\chi:=\chi_V^{-1}\chi_W$. We define
\[
  c_{\rho,d} =
  \begin{cases}
    1
      & \text{if } \kappa = 1,\\
    \varepsilon(\sigma)\varepsilon(\sigma \otimes \chi) \chi(-1)^{\frac{\dim(\sigma)}{2}}
      & \text{if } \kappa = 2, E=F, \\
      \varepsilon(\sigma \otimes \chi_V^{-1},\psi_2^E)
      & \text{if } \kappa = 2, E \neq F,
  \end{cases}
\]
When $\sigma$ is not of the same type as $\phi$, we define $c_{\rho,d}=1$.

Now define $C_V(\m,\eta):=(\m,C_V(\eta))$ where $C_V(\eta)([-\frac{d-1}{2},\frac{d-1}{2}]_{\rho})=c_{\rho,d}\eta([-\frac{d-1}{2},\frac{d-1}{2}]_{\rho})$.

\subsection{An algorithm for the theta correspondence}

Using the chains in the symmetrical Langlands data, we can express the local theta correspondence. Note that all the following propositions give explicit algorithms thanks to Remark \ref{rem:algoChains}.

\begin{prop} \label{prop:lpi}
Let $\pi \in \Irr(G(W_n))$. Let $\rho = |\cdot|^{\frac{\kappa -1}{2}}\chi_V$. Let $\Delta_1 \succ \cdots \succ \Delta_r$ be a chain of maximal length supported on $\Z_{\rho}$ such that $\Delta_r \in A_{\kappa}$. If no such chain exists, set $r=0$. Then $l(\pi)=2r+\kappa-2$.
\end{prop}

\begin{proof}
    This formula is a reformulation, in terms of symmetric multisegments, of \cite[Thm. 4.1]{AtobeGan} for tempered representations and \cite[Thm. 5.7]{BakicHanzer} for the general case.
\end{proof}

\begin{ex}
  \label{ex:lpi}
Assume that $\chi_V=1$. Let us take the representation of $\Sp_{40}(F)$, $\pi = L([-4,-2]+[-3,-3]+[-3, 2], S_1\oplus S_3\oplus S_5\oplus S_5\oplus S_7,\eta )$ with $\eta(S_1)=1$, $\eta(S_3)=-1$, $\eta( S_5)=1$ and $\eta(S_7)=-1$. The symmetrical Langlands data with labels, ordered from the largest to the smallest is
\begin{align*}
  &[3,3]+[2,4]+[-2,2]^{\ge 0}+[-2,3]+[-3,3]^{=0}+[-1,1]^{=0}+\\
  &[0,0]^{=0}+[-2,2]^{\le 0}+[-3,-3]+[-3,2]+[-4,-2].
\end{align*}
Thus a chain of maximal length ending in $A_{\kappa}$ is: $ [3,3] \succ [-2,2]^{\ge 0} \succ [-1,1]^{=0} \succ [0,0]^{=0}$. We get that $l(\pi)=2 \cdot 4+1-2=7$.
\end{ex}

\begin{prop}
    \label{prop:thetacomb}
     Let $\pi = L(D) \in \Irr(G(W_n))$, with $D=(\m,\eta)$. Let $\rho = |\cdot|^{\frac{\kappa -1}{2}}\chi_V$ and $\chi = \chi_V^{-1}\chi_W$. Let $l \in \ZZ$ such that $l \equiv \kappa \pmod{2}$.
     \begin{enumerate}
        \item \textbf{Going-down tower, low rank.} If $l(\pi)\ge l>0$. Let $\Delta=(\Delta_i)_{1 \le i \le r}$ be a maximal chain supported on $\Z_{\rho}$ such that $e(\Delta_1)=\frac{l-1}{2}$ and $\Delta_r \in A_{\kappa}$. Then 
        \[
            \theta^{\down}_l(\pi)= L(\chi C_V(\Gamma^{\down}(D,\Delta))).
        \]
        \item \textbf{Going-down tower, high rank.} If $l\le 0$ and $l(\pi)\ge 0$. Then 
        \[
            \theta^{\down}_l(\pi)= L(\chi C_V(D + D_0 + \Lambda_{1}^{\frac{-l+\kappa-2}{2}}))
        \]
        where $D_0$ is empty if $\kappa = 2$, and $D_0 = (\m_0,\eta_0)$ with $\m_0=[0,0]_{\chi_V}$ and $\eta_0(\m_0)=\eta(\m_0)$, if $\kappa=1$.
        \item \textbf{Going-up tower.} If $l \le -l(\pi)-2$ and $l(\pi)\ge 0$. Let $\Delta=(\Delta_i)_{1 \le i \le r}$ be a minimal chain supported on $\Z_{\rho}$ such that $e(\Delta_1)=\frac{l(\pi)-1}{2}$ and $\Delta_r \in A_{\kappa}$ (empty if $l(\pi)=0$). Then 
    \[
        \theta^{\up}_l(\pi)= L(\chi C_V(\Gamma^{\up}(D,\Delta)+\Lambda_{\frac{l(\pi)+\kappa+2}{2}}^{\frac{-l+\kappa-2}{2}})).
    \]
    \item \textbf{Coincident first occurrences.} If $l(\pi)=-1$ (in particular $\kappa = 1$) and $l \le l(\pi)$. Let $D_0 = (\m_0,\eta_0)$ with $\m_0=[0,0]_{\chi_V}$, and let $\eta_0$ be given by Theorem \ref{thm:Lang} (4) or (6). Then 
        \[
            \theta^{\diamondsuit}_l(\pi)= L(\chi (D + D_0 + \Lambda_{1}^{\frac{-l-1}{2}})).
        \]
     \end{enumerate}
\emph{Even orthogonal source.} Assume that $G(W_n)=\Oo(W_n)$ with $n$ even, and let $\phi_\pi$ be the parameter of $\pi$. In (1)--(3) the datum $D$ must be replaced by the symmetrical Langlands data $D^\diamond$ of $\pi^\diamond$,, $\diamondsuit\in\{\down,\up\}$, where
     \[
      \pi^{\down} =
      \begin{cases}
        \pi
          & \text{if } \eta(z_{\phi_\pi})\,\eta([0,0]_{\chi_V})=1,\\
        \pi\otimes\det
          & \text{otherwise,}
      \end{cases}
      \qquad \pi^{\up}=\pi^{\down}\otimes\det,
     \]  
     and the symmetrical Langlands data of $\pi\otimes\det$ are
given by Remark~\ref{rem:det}. In (4) one applies the formula to
$\pi$ and $\pi\otimes\det$, respectively, taking
$\eta_0(\m_0)=\eta(z_{\phi_\pi})$ in both cases.
     
     In the case $(G(W_n),H(V_m))=(\Mp(W_n),\Oo(V_m))$
with $m$ odd, we also need to specify the sign
$\nu_{\theta_l(\pi)}$. Writing $\phi_\pi$ for the
$L$-parameter of $\pi$, we have
\[
 \nu_{\theta_l(\pi)}
 =\eta(z_{\phi_\pi})\varepsilon(\phi_\pi)\chi_V(-1)^{n/2}.
\]
     
\end{prop}

\begin{proof}
    As for Proposition \ref{prop:lpi}, this is just a reformulation in terms of symmetric multisegments of the already known formulas: for tempered representations this is \cite[Thm. 4.3]{AtobeGan} and \cite[Thm. 4.5]{AtobeGan}; and for the general case, this is \cite[Thm. 6.1]{BakicHanzer}, \cite[Thm. 6.7]{BakicHanzer} and \cite[Thm. 6.8]{BakicHanzer}.
    For an even orthogonal source, the description of $\pi^{\down}$ is \cite[Rem. 4.2]{AtobeGan}. It also follows from (1) with $l=1$ and Theorem \ref{thm:Lang} (4): the datum $\Gamma^{\down}(D,\Delta)$ is then $D$ with one copy of $[0,0]_{\chi_V}$ removed, and the product of its signs must be $1$.
\end{proof}

\begin{ex}
  \label{ex:thetalift}
Let us come back to the Example \ref{ex:lpi}. Assume that $\chi_V=1$ and take $\pi = L([-4,-2]+[-3,-3]+[-3, 2], S_1\oplus S_3\oplus S_5\oplus S_5\oplus S_7,\eta )$ with $\eta(S_1)=1$, $\eta(S_3)=-1$, $\eta(S_5)=1$ and $\eta(S_7)=-1$. We have computed that $l(\pi)=7$ and a maximal chain of maximal length ending in $A_{\kappa}$ is $\Delta$: $ [3,3] \succ [-2,2]^{\ge 0} \succ [-1,1]^{=0} \succ [0,0]^{=0}$.

\begin{enumerate}
  \item Let us compute $\theta_{7}(\pi)$ in the going-down tower.
 \begin{align*}
  \Gamma^{\down}(D,\Delta) =& D + (-[3,3] - [-3,-3]) + (-[-2,2]+ [-1,1]) \\
  & +(-[-1,1]+[0,0]) - [0,0]
 \end{align*}

We get that
\[
  \theta^{\down}_{7}(\pi) = L([-4,-2]+[-3, 2], S_1\oplus S_3\oplus S_5\oplus S_7,\eta )
\]
with $\eta(S_1)=-1$, $\eta(S_3)=1$, $\eta(S_5)=1$ and $\eta(S_7)=-1$.
\item Now, let us compute $\theta_{-9}(\pi)$ in the going-up tower.
 \begin{align*}
  \Gamma^{\up}(D,\Delta) =& D + (-[3,3] - [-3,-3] + [3,4] + [-4,-3]) \\
  &+ (-[-2,2]-[-2,2]+ [-2,3]+ [-3,2]) \\
  & +(-[-1,1]+[-2,2]) + (-[0,0] + [-1,1]) + [0,0]
 \end{align*}

 We get that
\[
  \theta^{\up}_{-9}(\pi) =L([-4,-2]+[-4,-3]+2[-3,2], S_1 \oplus S_3\oplus S_5\oplus S_7,\eta )
\]
with $\eta(S_1)=-1$, $\eta(S_3)=1$, $\eta(S_5)=-1$ and $\eta(S_7)=-1$.
\end{enumerate}
\end{ex}

\section{Link with the Aubert--Zelevinsky involution}
\label{sec:ThetAZ}
In this section, we explain a link between the theta correspondence and the Aubert--Zelevinsky duality.

\bigskip

The combinatorial part of the theta correspondence involves only the cuspidal line $\ZZ_{\rho}$, where $\rho = |\cdot|^{\frac{\kappa-1}{2}}\chi_V$. For the purposes of the following definition, we may therefore restrict ourselves to data supported on this cuspidal line. Let $\Symm^{\varepsilon}_{\rho}$ be the subset of $\Symm^{\varepsilon}$ of the multisegments supported on $\ZZ_\rho$. We define a combinatorial map $\AD : \Symm^{\varepsilon}_{\rho} \to \Symm^{\varepsilon}_{\rho}$ as in Appendix \ref{sec:algogood}.

\begin{lem} \label{lem:ADinv}
Let $\rho = |\cdot|^{\frac{\kappa-1}{2}}\chi_V$. The map $\AD : \Symm^{\varepsilon}_{\rho} \to \Symm^{\varepsilon}_{\rho}$ is an involution that preserves the product of the signs (after the normalization $\eta \mapsto \lambda$ of Appendix \ref{sec:algogood}).
\end{lem}

\begin{proof}
  In the normalization $\lambda$ of Appendix~\ref{sec:algogood}, the algorithm only uses the ends, labels and signs of the segments, so it depends only on whether the line is integral or half-integral. Replacing $\chi_V$ by the trivial character of $F$ identifies $\Symm^{\varepsilon}_{\rho}$ with $\Symm^{\varepsilon}_{\rho_0}$, where $\rho_0=|\cdot|^{\frac{\kappa-1}{2}}$, compatibly with $\AD$. We may therefore assume that $\rho=\rho_0$. Then $\AD$ is the algorithm of \cite[§ 5.3.]{lanardminguez2025} for the good line $\ZZ_{\rho}$ of $\Sp_{2N}(F)$ if $\kappa=1$, and of split $\SO_{2N+1}(F)$ if $\kappa=2$. It is well defined on all of $\Symm^{\varepsilon}_{\rho}$ by \cite[Prop. 6.0.7]{lanardminguez2025} and it preserves the product of the signs by \cite[Prop. 7.3.2]{lanardminguez2025}; neither statement requires this product to be $1$.

  It remains to prove that $\AD$ is an involution. Let $D\in\Symm^{\varepsilon}_{\rho}$ and let $p$ be the product of its signs, counted with multiplicity. We use the same trick as in the proof of \cite[Lemma 10.2.3]{lanardminguez2025}: we add to $D$ a datum $D_{\mathrm{aux}}$ supported on other good lines, so that $D+D_{\mathrm{aux}}$ is the datum of a representation. Here, on the integral line, $D_{\mathrm{aux}}$ must also correct the parity of the dimension. Fix two distinct nontrivial quadratic characters $\chi_1,\chi_2$ of $F^{\times}$. Then $\chi_1$, $\chi_2$ and $\chi_1\chi_2$ are nontrivial, so the lines they define are distinct from $\ZZ_{\rho}$ and from each other.

  If $\kappa=1$, a parameter of $\Sp_{2N}(F)$ is orthogonal of odd dimension with trivial determinant, and the product of its signs is $1$. Every segment on $\ZZ_{\rho}$ contributes a trivial determinant, and the dimension of $D$ has the parity of its number $n$ of centered segments, counted with multiplicity. If $n$ is even, we take $D_{\mathrm{aux}}=[0,0]_{\chi_1}+[0,0]_{\chi_2}+[0,0]_{\chi_1\chi_2}$ with signs $p$, $1$, $1$; it adds $3$ to the dimension and has determinant $\chi_1\chi_2\cdot\chi_1\chi_2=1$. If $n$ is odd and $p=-1$, we take $D_{\mathrm{aux}}=[0,0]_{\chi_1}+[-1,1]_{\chi_1}$ with signs $1$ and $-1$. If $n$ is odd and $p=1$, we take $D_{\mathrm{aux}}=\emptyset$.

  If $\kappa=2$, a parameter of split $\SO_{2N+1}(F)$ is symplectic, so it has even dimension and no condition on the determinant, and the product of its signs is $1$. Every datum on $\ZZ_{\rho}$ has even dimension. We take $D_{\mathrm{aux}}=\emptyset$ if $p=1$, and $D_{\mathrm{aux}}=[-\frac12,\frac12]_{\chi_1}$ with sign $-1$ if $p=-1$.

  In all cases $L(D+D_{\mathrm{aux}})=\pi$ for an irreducible representation $\pi$ of $\Sp_{2N}(F)$ (resp. split $\SO_{2N+1}(F)$), by Theorem~\ref{thm:Lang} (4) and (6) and the Langlands classification. By \cite[Thm. 5.4.1]{lanardminguez2025}, $L(\AD(\AD(D+D_{\mathrm{aux}})))=\hat{\hat\pi}=L(D+D_{\mathrm{aux}})$. The algorithm is computed line by line, $\AD=\oplus_{\rho}\AD_{\rho}$ \cite[§ 5]{lanardminguez2025}, and preserves supports, so the part of $\AD(\AD(D+D_{\mathrm{aux}}))$ supported on $\ZZ_{\rho}$ is $\AD(\AD(D))$. Hence $\AD(\AD(D))=D$.
\end{proof}

\begin{rem}
  Let $\pi = L(D) \in \Irr(G(W_n))$. Let $\hat{\pi}$ be the Aubert--Zelevinsky dual of $\pi$. If $G(W_n)$ is a symplectic group or a split odd orthogonal group, then $\hat{\pi}=L(\AD(D))$ by \cite[Thm. 5.4.1]{lanardminguez2025} (which is stated for $\SO_{2n+1}$; recall that $\Oo(W_n)=\SO(W_n)\times\{\pm 1\}$ for $n$ odd). This formula is expected to hold for all the groups considered here.
\end{rem}

For $h \in \NN^*$, we denote by $S_h := [-(h-1)/2,(h-1)/2]_{\chi_V}$ the centered segment corresponding to the summand $\chi_V \boxtimes S_h$ under $\trans$. For convenience, we will sometimes write $S_h^{\eta(S_h)}$ for the segment $S_h$ equipped with the sign $\eta(S_h)$. By convention $S_0$ is empty.

For $D=(\m,\eta) \in \Symm^{\varepsilon}$, the truncation $D_{\le h} = (\m_{\le h},\eta_{\le h}) \in \Symm^{\varepsilon}$ consists of a symmetric multisegment $\m_{\leq h}$ composed of the segments of $\m$ included in $S_h$ (with their multiplicities) and $\eta_{\le h}=\eta_{|\m_{\le h}}$.

\bigskip

For $D \in \Symm^{\varepsilon}$ we also need to define a certain sign associated to $D_{\le h}$.

\begin{defi}
\label{def:sign}
    Let $D=(\m,\eta) \in \Symm^{\varepsilon}$ and $h \in \NN^{*}$. Let $n_h$ be the number of centered segments in $D_{\le h}$ (counted with multiplicities). If $\kappa=1$, we also assume that $[0,0]_{\chi_V} \in \m$. Then we define $s_h(D)$ by
\[
  s_h(D) =
  \begin{cases}
    (-1)^{n_h+1}\eta([0,0]_{\chi_V}),
      & \text{if } \kappa = 1,\\
    (-1)^{n_h+1}\epsilon \delta(\chi_V = 1)
      & \text{if } \kappa = 2, E=F, m \not\equiv n \pmod{2} \\
      (-1)^{n_h}
      & \text{if } \kappa = 2, E \neq F, m \equiv n \pmod{2}.
  \end{cases}
\]
When $D$ is clear from the context, we will write $s_h = s_h(D)$.
\end{defi}

First, we can recover the first-occurrence indices using $\AD$.

\begin{prop}
    \label{prop:ADlpi}
Let $\pi = L(D) \in \Irr(G(W_n))$. Let $h \in \NN^{*}$ such that $h \equiv \kappa \pmod{2}$. Then 
\[
    S_h \in \AD(D_{\le h}) \Leftrightarrow h \le l(\pi).
\]
Moreover, when $h \le l(\pi)$, then $\eta_{\AD(D_{\le h})}(S_h) = s_h$.
\end{prop}

\begin{proof}
    With the notation from \cite{lanardminguez2025}, we get from \cite[Def. 5.3.3]{lanardminguez2025} and \cite[Thm. 5.4.1]{lanardminguez2025} that $\AD(D_{\le h})=(\m_1,\eta_1)+\AD(\m^{\#},\eta^{\#})$. By \cite[Prop. 6.0.6]{lanardminguez2025}, $S_h \in \AD(D_{\le h})$ if and only if $\m_1 = S_h$. From the definition of $\m_1$, we get that $\m_1 = S_h$ if and only if the initial sequence of the algorithm  $\Delta_1,\cdots,\Delta_k$ satisfies that $e(\Delta_1)=\frac{h-1}{2}$ and $\Delta_k \in A_{\kappa}$. Note that if this initial sequence exists, it is a maximal chain with $e(\Delta_1)=\frac{h-1}{2}$ of length $k  =  \frac{h - \kappa + 2}{2}$. Let $r$ be the length of a chain of maximal length in $\pi$ supported on $\ZZ_{\rho}$ and ending in $A_{\kappa}$. Thus $\m_1 = S_h$ if and only if $k \le r$ if and only if $h \le 2r + \kappa - 2 = l(\pi)$ by Proposition \ref{prop:lpi}. Moreover, by definition, when $\m_1 = S_h$, we have that $\eta_1(\m_1) = s_h(D)$ (see \cite[§5.3.2.]{lanardminguez2025}).
\end{proof}

Let $\iota$ be the involution that changes all the signs of a data $D \in \Symm^{\varepsilon}$.

\begin{thm}
    \label{thm:thetAZ}
Let $\pi = L(D) \in \Irr(G(W_n))$. Let $\chi =\chi_V^{-1}\chi_W$. Let $l \in \ZZ$ such that $l \equiv \kappa \pmod{2}$ and set $h=|l|$.
     \begin{enumerate}
        \item \textbf{Going-down tower, low rank.} If $l(\pi) \ge l>0$. Then
        \[
            \theta^{\down}_l(\pi)=L(\chi C_V((D-D_{\le h}) + \iota(\AD(\AD(D_{\le h}) - S_h)))).
        \]
        \item \textbf{Going-down tower, high rank.} If $l\le 0$ and $l(\pi)\ge 0$. Then
        \[
            \theta^{\down}_l(\pi)=L(\chi C_V((D-D_{\le h}) + \iota(\AD(\AD(D_{\le h}) + S_h^{s_h})))).
        \]
        \item \textbf{Going-up tower.} If $l\le -l(\pi)-2$ and $l(\pi)\ge 0$. Then
        \[
            \theta^{\up}_l(\pi)=L(\chi C_V((D-D_{\le h}) + \iota(\AD(\AD(D_{\le h}) + S_h^{-s_h})))).
        \]
        \item \textbf{Coincident first occurrences.} Assume that $l(\pi)=-1$. If $l\le l(\pi)$.   Let \(t_\diamondsuit\) be the sign of the new block \(\chi_W\boxtimes S_1\) in the first lift in the chosen family, as in Theorem \ref{thm:Lang} (4) or (6). Now set \(s_{h,\diamondsuit}=(-1)^{n_h+1}t_\diamondsuit\).
        Then
        \[
            \theta^{\diamondsuit}_l(\pi)=L(\chi ((D-D_{\le h}) + \iota(\AD(\AD(D_{\le h}) + S_h^{s_{h,\diamondsuit}})))).
        \]

     \end{enumerate}
    If $G(W_n)=O(W_n)$ with $n$ even, then in (1)--(3) the
datum $D$, including the term $D-D_{\leq h}$ and the sign
$s_h=s_h(D)$, is replaced by $D^\diamond$ as in \ref{prop:thetacomb}. In (4) one takes $t_\diamond=\eta(z_\phi)$
and applies the formula to $\pi$ and $\pi\otimes\det$.
\end{thm}

\begin{proof}
    Let us start by the going-down tower with $l>0$. Let $\rho = |\cdot|^{\frac{\kappa-1}{2}}\chi_V$. Let $\Delta=(\Delta_i)_{1 \le i \le r}$ be a maximal chain supported on $\Z_{\rho}$ such that $e(\Delta_1)=\frac{l-1}{2}$ and $\Delta_r \in A_{\kappa}$. By Proposition \ref{prop:thetacomb} $\theta^{\down}_l(\pi)=L(\chi C_V(\Gamma^{\down}(D,\Delta)))$. Note that $\Gamma^{\down}$ only modifies $D_{\le l}$, so that $\Gamma^{\down}(D,\Delta) =\Gamma^{\down}(D_{\le l},\Delta) + (D-D_{\le l})$. In $D_{\le l}$, $e(\Delta_1)$ is the maximum of the ends of segments, so that $\Delta$ is the initial sequence in the algorithm as defined in \cite[§5.3.2.]{lanardminguez2025}. Moreover, with the notation of \cite{lanardminguez2025}, if $D_{\le l}=(\m_{\le l},\eta_{\le l})$ we get that $\Gamma^{\down}(D_{\le l},\Delta) = \iota (\m_{\le l}^{\#},\eta_{\le l}^{\#})$. From \cite[Def. 5.3.3]{lanardminguez2025} and \cite[Thm. 5.4.1]{lanardminguez2025} we get that $\AD(D_{\le l})=(\m_1,\eta_1) + \AD(\m_{\le l}^{\#},\eta_{\le l}^{\#})$. Here, $\m_1 = [-e(\Delta_1),e(\Delta_1)]_{\chi_V}=S_l$ with sign $s_l(D)$. Thus
    \[
        \Gamma^{\down}(D_{\le l},\Delta) = \iota(\AD(\AD(D_{\le l})-S_l)).
    \]
    The result follows.

    \medskip

    Now assume that $l(\pi)\ge 0$, and let $l\le 0$ (going-down tower) or $l\le -l(\pi)-2$ (going-up tower). To do that we use \cite{bonnel}. First let us notice that $\Gamma^{\up}(D,\Delta) =\Gamma^{\up}(D_{\le h},\Delta) + (D-D_{\le h})$. We define $s_{h,\diamondsuit}$ by $s_{h,\down}=s_h$ and $s_{h,\up}=-s_h$. With the notations of \cite[§4]{bonnel}, let $\mathfrak{s}_{\diamondsuit}:=S_h^{s_{h,\diamondsuit}}$. Then $\CT_{\mathfrak{s}_{\up}}(D_{\le h}) = \iota(\Gamma^{\up}(D_{\le h},\Delta)+\Lambda_{\frac{l(\pi)+\kappa+2}{2}}^{\frac{-l+\kappa-2}{2}})$ and $\CT_{\mathfrak{s}_{\down}}(D_{\le h}) = \iota(D_{\le h} + D_0 + \Lambda_{1}^{\frac{-l+\kappa-2}{2}})$ (with the notations of Proposition \ref{prop:thetacomb}). Thus 
    \[
      \theta^{\diamondsuit}_l(\pi)=L(\chi C_V((D-D_{\le h}) + \iota(\CT_{\mathfrak{s}_{\diamondsuit}}(D_{\le h})))).
    \]

    By \cite[Thm. 5.1.1]{bonnel}, if $D' = \AD(D_{\le h})$, we get $\AD(D' + \mathfrak{s}_{\diamondsuit})=\CT_{\mathfrak{s}_{\diamondsuit}}(\AD(D'))$. This gives $\CT_{\mathfrak{s}_{\diamondsuit}}(D_{\le h}) = \AD(\AD(D_{\le h}) + \mathfrak{s}_{\diamondsuit})$ and we get the result.

    \medskip

    The last case to do is $l(\pi)=-1$. The initial sequence in $\iota(D_{\le h} + D_0 + \Lambda_{1}^{\frac{-l-1}{2}})$ is $[(h-1)/2,(h-1)/2]_{\chi_V}$,...,$[0,0]_{\chi_V}$. Thus $\AD(\iota(D_{\le h} + D_0 + \Lambda_{1}^{\frac{-l-1}{2}})) = S_h^{s_{h,\diamondsuit}} + \AD(D_{\le h})$ and we get the result by Proposition \ref{prop:thetacomb}.
\end{proof}

\begin{rem}
    As we have seen in Theorem \ref{thm:thetAZ}, up to some sign and character corrections, the theta correspondence is essentially adding or removing $S_{h}$ in $\AD(D_{\le h})$. By Proposition \ref{prop:ADlpi} it is only possible to remove an $S_{h}$ if $h \le l(\pi)$. Now, to add $S_{h}$ to $\AD(D_{\le h})$, the only obstruction is that if $S_{h} \in \AD(D_{\le h})$, we must have an $S_{h}$ with the same sign. So from Proposition \ref{prop:ADlpi}, if $h \le l(\pi)$, we can only add an $S_{h}$ with sign $s_{h}(D)$; but for $h > l(\pi)$ we can choose the sign as we want. This is consistent with $l^{\down}=l(\pi)$, $l^{\up}=-l(\pi)-2$ and the conservation relation. It is not an independent proof of the latter, which was used to identify the going-up family.
\end{rem}

\begin{ex}
  Let us see how this result works with the results of Example \ref{ex:thetalift}. Assume that $\chi_V=1$ and take $\pi = L([-4,-2]+[-3,-3]+[-3, 2], S_1^+\oplus S_3^-\oplus S_5^+\oplus S_5^+\oplus S_7^-)$. Here $D-D_{\le 7} = [-4,-2] + [2,4]$. And
  \begin{align*}
    \AD(D_{\le 7}) =& ([-3,-2]+[-3,-3]+[-2,-1]+[-2,-2]+[-2,-2]\\
    &+[-1,0]+[-1,-1]+[-1,-1]\\
    &, S_1^- \oplus S_1^- \oplus S_1^- \oplus S_3^- \oplus S_7^+).
  \end{align*}

  Now 
  \begin{align*}
    \AD(\AD(D_{\le 7})- S_7^+) =& ([-3, 2], S_1^+\oplus S_3^-\oplus S_5^-\oplus S_7^+).
  \end{align*}
We recover that $L(\theta^{\down}_{7}(\pi)) = \iota\AD(\AD(D_{\le 7})-S_7^+)+ (D-D_{\le 7})$.

\bigskip

  For $l=-9$. We have that $D_{\le 9}=D$.
  \begin{align*}
    \AD(D_{\le 9}) =& ([-4,-2]+[-3,-1]+[-3,-3]+[-2,-2]+[-2,-2]\\
    &+[-1,0]+[-1,-1]+[-1,-1]\\
    &, S_1^- \oplus S_1^- \oplus S_1^- \oplus S_5^- \oplus S_7^+).
  \end{align*}
  And, adding $S_9$ with sign $-1$ gives
  \begin{align*}
    \AD(\AD(D_{\le 9})+ S_9^-) =&([-4,-2]+[-4,-3]+2[-3,2], S_1^+ \oplus S_3^-\oplus S_5^+\oplus S_7^+).
  \end{align*}
  We recover that $\theta^{\up}_{-9}(\pi) = L(\iota\AD(\AD(D_{\le 9})+ S_9^-))$.
\end{ex}

\begin{rem}
  \label{rem:typeII}
There is an analogous formula for type II dual pairs. Let us consider the dual pair $(\GL_n(F),\GL_{n+h}(F))$ with $h>0$.

Let $\pi \in \Irr(\GL_n(F))$ and $\m \in \Mult$ such that $\pi^{\vee} = L(\m)$. We denote by $\m^{t}\in \Mult$ the multisegment produced by the M{\oe}glin--Waldspurger algorithm \cite{MW} such that $\widehat{(\pi^{\vee})}=L(\m^t)$.

Write $S_h=\left[\frac{1-h}{2},\frac{h-1}{2}\right]_{\mathbf1}$ and $\Sigma_h=\sum_{j=0}^{h-1} \left[\frac{1-h}{2}+j,\frac{1-h}{2}+j\right]_{\mathbf1}$. Then by \cite[Cor. 6.3]{Minguez} $\theta_{n+h}(\pi)=L(\m + \Sigma_h)$. Let $\m_{\le h}$ be the multisegment composed of segments of $\m$ included in $S_h$ (counted with multiplicities). Then $(\m_{\le h}^t + S_h)^t = \m_{\le h} + \Sigma_h$. We get an analogous formula as in Theorem \ref{thm:thetAZ} for type II dual pairs:
\[
  \theta_{n+h}(\pi)=L \left( (\m - \m_{\le h}) + ((\m_{\le h})^t + S_h)^t\right).
\]
\end{rem}

\begin{rem}
  \label{rem:finiteHowe}
For unipotent representations, a finite-field analogue of the formula
in Theorem~\ref{thm:thetAZ}, with Alvis--Curtis duality in place of
Aubert--Zelevinsky duality, selects an irreducible constituent of the
Howe lift. This constituent agrees with Pan's $\underline{\theta}(\pi)$ (\cite{PanEta}) whenever the latter is defined.
\end{rem}

Consider the pair $(\Sp_{2n},\Oo_{2m}^{\epsilon})$ over a finite field
of odd cardinality, with the target Witt tower $\epsilon\in\{+,-\}$
fixed. Let $\pi$ be an irreducible unipotent representation of
$\Sp_{2n}$. Its Lusztig symbol \cite{Lusztig} is determined by its defect $\delta$
and a bipartition $(\alpha,\beta)$, for which we use the conventions
of \cite{PanHowe}. In analogy with the Langlands notation of this paper,
we write
\[
  D=(\beta^t,\alpha^t),
\]
where $t$ denotes transposition. On bipartitions, write
$\AC(X,Y)=(Y^t,X^t)$ for Alvis--Curtis duality and put
$\iota(X,Y)=(Y,X)$.

For an integer $h\geq 0$ and a partition
$\lambda=(\lambda_1,\lambda_2,\ldots)$, put
$\lambda_{\leq h}=(\lambda_1,\ldots,\lambda_h)$, padding with zeros
if necessary. We apply this truncation to each component of a
bipartition. We use $+$, $-$ and $\subseteq$ for multiset union,
difference and inclusion of parts in each component. Write
\[
  S_h^+=((h),\emptyset),\qquad S_h^-=(\emptyset,(h)),
  \qquad S_0^\pm=(\emptyset,\emptyset).
\]
Put
\[
  c_+=\frac{1-\delta}{2},\qquad c_-=\frac{1+\delta}{2},\qquad
  l=n+c_\epsilon-m,\qquad h=|l|.
\]

Write $m^{\epsilon}(\pi)$ for the least $m$ such that $\pi$ has a
nonzero Howe lift to $\Oo_{2m}^{\epsilon}$, and put
$l^{\epsilon}(\pi)=n+c_\epsilon-m^{\epsilon}(\pi)$.
As in Proposition~\ref{prop:ADlpi}, the first-occurrence index can
be read off from the dual of the truncated parameter.

\begin{lem}
For every integer $h\geq 0$, we have
\[
  S_h^{\epsilon}\subseteq\AC(D_{\leq h})
  \quad\Longleftrightarrow\quad h\leq l^{\epsilon}(\pi).
\]
\end{lem}

\begin{proof}
Pan's computation of the minimal rank in each tower
\cite[Lem.~3.1 and proof of Lem.~3.2]{PanPreservation} gives
$l^+(\pi)=\alpha_1$ and $l^-(\pi)=\beta_1$. Since
\[
  \AC(D_{\leq h})
  =\bigl((\min(\alpha_i,h))_{i\geq 1},
         (\min(\beta_j,h))_{j\geq 1}\bigr),
\]
the assertion follows.
\end{proof}

For $l\leq l^\epsilon(\pi)$, let
$\theta^\epsilon_{\mathrm{AC},l}(\pi)$ be the representation
whose associated bipartition, in the above convention, is
\[
  \iota\!\left(
    (D-D_{\leq h})+
    \begin{cases}
      \AC\bigl(\AC(D_{\leq h})+S_h^{-\epsilon}\bigr), & l\leq 0,\\[2pt]
      \AC\bigl(\AC(D_{\leq h})-S_h^{\epsilon}\bigr),  & l>0.
    \end{cases}
  \right).
\]
The target symbol has defect $1-\delta$ in the split tower and
$-1-\delta$ in the nonsplit tower.

\begin{lem}
For $l\leq l^{\epsilon}(\pi)$, the representation
$\theta_{\AC,l}^{\epsilon}(\pi)$ is an irreducible constituent of the
finite Howe lift of $\pi$. It agrees with Pan's $\underline{\theta}(\pi)$
whenever the latter is defined.
\end{lem}

\begin{proof}
We treat the split tower. The nonsplit case follows by interchanging
$\alpha$ and $\beta$. If $l\leq 0$, our rule gives the bipartition
$(\beta\cup(h),\alpha)$ in Pan's notation. Taking $k=0$ and $\tau=h$
in \cite[\S4.1.1]{PanEta} identifies this bipartition with that of
$\underline{\theta}(\pi)$ by \cite[(4.15)]{PanEta}, so it occurs in
the Howe lift.

Suppose now that $l>0$. Then $h=l\leq\alpha_1$. Our rule gives the
bipartition $(\beta,\gamma)$, where $\gamma$ is obtained by shortening
the first $h$ columns of $\alpha$ by one and reordering them. Thus
$\alpha_i^t-1\leq\gamma_i^t\leq\alpha_i^t$ for every $i$, and
$(\beta,\gamma)$ occurs in the Howe lift by the interlacing criterion
of \cite[Thm.~1.8]{PanHowe}. By \cite[Rem.~4.5 and \S4.3]{PanEta},
$\underline{\theta}(\pi)$ is defined precisely when $\alpha$ contains
a part $h$. In that case, shortening the first $h$ columns amounts
to deleting one part $h$ from $\alpha$, so the two constructions agree.
\end{proof}

\appendix

\section{The algorithm $\AD$}

\subsection{Good cuspidal lines}
The definition of the algorithm $\AD$ of \cite{lanardminguez2025} depends on the cuspidal line which can be good, bad or ugly. Only the good case is of interest to us in this paper. Thus in this section, we recall the definition of a good cuspidal line.

\bigskip

We define a parameter sign $\alpha$ by

\[
  \alpha =
  \begin{cases}
    (-1)^{n-1}
      & \text{if } G=\U_{n},\\
    +1
      & \text{if } G=\SO_{2n} \text{ or } G=\Sp_{2n}\\
    -1
      & \text{if } G=\Mp_{2n} \text{ or } G=\SO_{2n+1}\\
  \end{cases}
\]

Let $\rho \in \Cusp^{\GL}$ that we write $\rho = | \cdot|^x \rho_u$ with $\rho_u$ unitary. For $\rho_u \simeq \rho_u^*$, write $s(\rho_u)$ for its (conjugate-)self-dual sign. Then the cuspidal line $\ZZ_{\rho}$ is said to be of good parity if $\rho_u \simeq \rho_u^*$, $x \in \frac{1}{2}\ZZ$ and
\[
  s(\rho_u)(-1)^{2x}=\alpha.
\]

\subsection{The algorithm $\AD$ in the good case}
\label{sec:algogood}

In this section we recall the algorithm $\AD$ in the good case of \cite[§ 5.3.]{lanardminguez2025}.

\bigskip

We fix $\rho \in \Cusp^{\GL}$ such that $\ZZ_{\rho}$ is of good parity. We write $\rho = | \cdot|^x \rho_u$ with $\rho_u$ unitary. In this section all the representations are supported on $\ZZ_{\rho}$. Let $(\m,\eta) \in \Symm^{\varepsilon}$ supported on $\ZZ_{\rho}$ and set $(y,\eta)=s(\m,\eta) \in \USymm^{\varepsilon}$.

\bigskip

In \cite{lanardminguez2025}, the algorithm $\AD$ is defined for the groups $\Sp_{2n}$ and $\SO_{2n+1}$. We extend here the definition to the groups considered here. To give a uniform presentation for all the groups that is similar to the definition of \cite{lanardminguez2025} we replace the signs $\eta$ by $\lambda$, where $\lambda$ is defined as follows. For $\Delta=[-d,d]_{\rho_u}$ a centered segment supported on $\ZZ_{\rho}$, we define $\lambda(\Delta)$ by

\[
  \lambda(\Delta) =
  \begin{cases}
    -\eta(\Delta)
      & \text{if } G=\Mp_{2n},\ \rho_u=1,\ d \in \frac{1}{2}\ZZ \setminus \ZZ,\\
    \eta(\Delta)
      & \text{otherwise.}
  \end{cases}
\]

\bigskip

We can now define the algorithm. Let $e_{\max}$ be the biggest coefficient of the segments of $\m$ (hence the biggest end). The first step of the algorithm is to define a sequence $\Delta_{1} \succeq \cdots \succeq \Delta_{l}$ of segments in $y$. The segment $\Delta_{1}$ is the biggest (for $\preceq$) segment of $y$ such that $e(\Delta_1) = e_{\max}$. We define inductively the other segments. Let $j \ge 1$ and assume that $\Delta_j$ is defined. If $\Delta_{j}$ is one of the following segments, $[0,0]_{\rho_u}^{\ge 0}$, $[0,0]_{\rho_u}^{=0}$, $[1/2,1/2]_{\rho_u}$, $[-1/2,1/2]_{\rho_u}^{\ge 0}$, $[-1/2,1/2]_{\rho_u}^{=0}$ with $\lambda([-1/2,1/2]_{\rho_u})=-1$; then $j = l$. Otherwise, $\Delta_{j+1}$ is (if it exists) the biggest segment of $y$ such that:
\begin{itemize}
    \item $\Delta_{j+1} \preceq \Delta_j$;
    \item $e(\Delta_{j+1}) = e(\Delta_{j})-1$;
    \item if $c(\Delta_{j+1})= c(\Delta_{j})=0$ then $\lambda(\Delta_{j+1})=-\lambda(\Delta_{j})$.
\end{itemize}
If such a $\Delta_{j+1}$ does not exist then $j=l$. The sequence $\Delta_1,\cdots,\Delta_l$ is called the \emph{ initial sequence in the algorithm}.

\bigskip

Define $\lambda_0 \in \{-1,1\}$ by $\lambda_0 := -1$ if $\Delta_{l}$ is one of the following segments: $[0,0]_{\rho_u}^{\ge 0}$, $[0,0]_{\rho_u}^{=0}$, $[1/2,1/2]_{\rho_u}$, $[-1/2,1/2]_{\rho_u}^{\ge 0}$, $[-1/2,1/2]_{\rho_u}^{=0}$ with $\lambda([-1/2,1/2]_{\rho_u})=-1$. Otherwise, $\lambda_0 := 1$.

\bigskip

We now define two symmetrical multisegments $(\m_1,\lambda_1)$ and $(\m^{\#},\lambda^{\#})$.

\bigskip

\textbf{The pair $(\m_1,\lambda_1)$:}

\begin{enumerate}
  \item If $\lambda_0 = 1$. Then
          \[
              \m_1 := [e(\Delta_{l}),e(\Delta_{1})]_{\rho_u} + [-e(\Delta_{1}),-e(\Delta_{l})]_{\rho_u}
          \]

    \item If $\lambda_0 = -1$. Then
          \[
              \m_1 := [-e(\Delta_{1}),e(\Delta_{1})]_{\rho_u}.
          \]

          Since $\m_1$ is centered, we need to define its sign. Let $n_0$ be the number of centered segments in $\m$, that is $n_0 = \card \{\Delta \in \m, c(\Delta)=0\}$.

          \begin{itemize}
            \item If $x \in \ZZ$ then
            \[
              \lambda_1(\m_1):=(-1)^{n_0 + 1} \lambda([0,0]_{\rho_u}).
          \]
          \item If $x \in \frac{1}{2}\ZZ \setminus \ZZ$ then
            \[
              \lambda_1(\m_1):=(-1)^{n_0}.
          \]
          \end{itemize}
\end{enumerate}

\textbf{The pair $(\m^{\#},\lambda^{\#})$:}

One can define the contragredient of an element of $\USeg$ in the following way. For $\Delta^{\clubsuit} \in \USeg$, we define $(\Delta^{\clubsuit})^{*} \in \USeg$, by
\begin{enumerate}
  \item If $c(\Delta) > 0$, then $(\Delta^{\ge 0})^{*} = (\Delta^{*})^{\le 0}$.
  \item If $c(\Delta) < 0$, then $(\Delta^{\le 0})^{*} = (\Delta^{*})^{\ge 0}$.
  \item If $c(\Delta) = 0$ and $\clubsuit$ is $\le 0$ then $(\Delta^{\le 0})^{*} = (\Delta^{*})^{\ge 0}$.
  \item If $c(\Delta) = 0$ and $\clubsuit$ is $=0$ or $\ge 0$, then $(\Delta^{\clubsuit})^{*} = (\Delta^{*})^{\clubsuit}$.
\end{enumerate}

Let us write $y = \Lambda_1 + \cdots + \Lambda_k$, with $\Lambda_1 \succeq \cdots \succeq \Lambda_k$. From $\Delta_1,\cdots,\Delta_l$ we construct two sequences $i_1,\cdots,i_l$ and $i'_1,\cdots,i'_l$. Let $1 \le j \le l$ and define 
\[
  i_j := \min \{ i \in \{1,\dots,k\}, \Lambda_i= \Delta_j \}
\]
and
\[
  i'_j := \min \{ i \in \{1,\dots,k\}, \Lambda_i= \Delta^{*}_j \}.
\]

We define $\m^{\#} = \Lambda^{\#}_1 + \Lambda^{\#}_2 + \cdots + \Lambda^{\#}_k$ (with the $\Lambda^{\#}_i$ possibly empty) by
\[
    \Lambda^{\#}_i = \left\{
    \begin{array}{ll}
        p(\Lambda_i)           & \text{if } i \notin \{ i_1, \cdots,i_l \} \text{ and } i \notin \{ i'_1,\dots,i'_l \} \\
        p(\Lambda_i)^{-}       & \text{if } i \in \{ i_1,\dots,i_l \} \text{ and } i \notin \{ i'_1,\dots,i'_l \}    \\
        {}^{-}p(\Lambda_i)     & \text{if } i \notin \{ i_1,\dots,i_l \} \text{ and } i \in \{ i'_1,\dots,i'_l \}    \\
        {}^{-}p(\Lambda_i)^{-} & \text{if } i \in \{ i_1,\dots,i_l \} \text{ and } i \in \{ i'_1,\dots,i'_l \}
    \end{array}
    \right.
\]

We are left to define the signs of the centered segments of $\m^{\#}$. Let $\Lambda^{\#}_i$ be a centered segment of $\m^{\#}$ supported in $\Z_\rho$.
\begin{itemize}
  \item If there exists $1 \le j \le l$ such that $\Lambda^{\#}_i=\Lambda^{\#}_{i_j}$ and $c(\Delta_j)=0$; then $\lambda^\#(\Lambda^{\#}_i)=\lambda_0  \lambda(\Delta_j)$.
  \item If there exists $1 \le j \le l$ such that $\Lambda^{\#}_i=\Lambda^{\#}_{i_j}$ and $c(\Delta_j)=1/2$; then $\lambda^\#(\Lambda^{\#}_i)=\lambda_0  (-1)  \lambda(\Lambda^{\#}_i)$.
  \item Otherwise, $\lambda^\#(\Lambda^{\#}_i)=\lambda_0  \lambda(\Lambda^{\#}_i)$.
\end{itemize}

\begin{defi}
  The algorithm $\AD$ on the good cuspidal line $\ZZ_{\rho}$ is defined inductively by
  \[
      \AD(\m,\lambda)=(\m_1,\lambda_1)+\AD(\m^{\#},\lambda^{\#}).
  \]
\end{defi}

\bibliographystyle{amsalpha}
\bibliography{biblio}

\end{document}

%% file: macros.tex
\swapnumbers 
\theoremstyle{definition} 
\newtheorem{defi}{Definition}[subsection] 
\theoremstyle{plain} 
\newtheorem{prop}[defi]{Proposition} 
\newtheorem{lem}[defi]{Lemma} 
\newtheorem{thm}[defi]{Theorem} 

\theoremstyle{remark}
\newtheorem{rem}[defi]{Remark} 
\newtheorem{ex}[defi]{Example} 

\newcommand{\ZZ}{\mathbb{Z}}
\newcommand{\NN}{\mathbb{N}}

\DeclareMathOperator{\Irr}{Irr}
\DeclareMathOperator{\card}{card}
\DeclareMathOperator{\Mult}{Mult}
\DeclareMathOperator{\Symm}{Symm}
\DeclareMathOperator{\USymm}{\mathfrak{S}ymm}
\DeclareMathOperator{\USeg}{\mathfrak{S}eg}
\DeclareMathOperator{\AD}{AZ}
\DeclareMathOperator{\AC}{AC}
\DeclareMathOperator{\CT}{CT}

\DeclareMathOperator{\tr}{tr}

\newcommand{\Z}{\mathbb{Z}}
\newcommand{\R}{\mathbb{R}}
\newcommand{\C}{\mathbb{C}}

\renewcommand{\AA}{\mathcal{A}}

\newcommand{\GL}{\mathrm{GL}}
\newcommand{\SL}{\mathrm{SL}}
\newcommand{\Oo}{\mathrm{O}}
\newcommand{\SO}{\mathrm{SO}}
\newcommand{\Sp}{\mathrm{Sp}}
\newcommand{\Mp}{\mathrm{Mp}}
\newcommand{\U}{\mathrm{U}}

\newcommand{\Rep}{\mathrm{Rep}}
\newcommand{\Data}{\mathrm{Data}}

\newcommand{\temp}{\mathrm{temp}}

\newcommand{\Ind}{\mathrm{Ind}}

\newcommand{\soc}{\mathrm{soc}}

\newcommand{\Seg}{\mathrm{Seg}}

\def\m{\mathfrak{m}}
\def\s{\mathfrak{s}}
\def\n{\mathfrak{n}}
\def\soc{{\rm soc}}
\def\X{{\rm X}}

\newcommand{\Cusp}{\mathscr{C}}

\newcommand{\resp}{resp.~}

\DeclareMathOperator{\trans}{trans}

\newcommand{\down}{\mathrm{down}}
\newcommand{\up}{\mathrm{up}}

%% file: ThetAZ.bbl
\providecommand{\bysame}{\leavevmode\hbox to3em{\hrulefill}\thinspace}
\providecommand{\MR}{\relax\ifhmode\unskip\space\fi MR }
\providecommand{\MRhref}[2]{%
  \href{http://www.ams.org/mathscinet-getitem?mr=#1}{#2}
}
\providecommand{\href}[2]{#2}
\begin{thebibliography}{KMSW14}

\bibitem[AG17]{AtobeGan}
Hiraku Atobe and Wee~Teck Gan, \emph{Local theta correspondence of tempered
  representations and {L}anglands parameters}, Invent. Math. \textbf{210}
  (2017), no.~2, 341--415. \MR{3714507}

\bibitem[Art13]{Arthur}
James Arthur, \emph{The endoscopic classification of representations}, American
  Mathematical Society Colloquium Publications, vol.~61, American Mathematical
  Society, Providence, RI, 2013, Orthogonal and symplectic groups. \MR{3135650}

\bibitem[Aub95]{Au}
Anne-Marie Aubert, \emph{Dualit\'e dans le groupe de {Grothendieck} de la
  cat\'egorie des repr\'esentations lisses de longueur finie d'un groupe
  r\'eductif {$p$}-adique}, Trans. Amer. Math. Soc. \textbf{347} (1995), no.~6,
  2179--2189. \MR{1285969}

\bibitem[BH21]{BakicHanzer}
Petar Baki\'c and Marcela Hanzer, \emph{Theta correspondence for {$p$}-adic
  dual pairs of type {I}}, J. Reine Angew. Math. \textbf{776} (2021), 63--117.
  \MR{4279104}

\bibitem[Bon26]{bonnel}
Nans Bonnel, \emph{Aubert duality and co-tempered {L}anglands data}, 2026,
  Preprint, arXiv:2607.07512.

\bibitem[CZ21a]{ChenZou}
Rui Chen and Jialiang Zou, \emph{Local {L}anglands correspondence for even
  orthogonal groups via theta lifts}, Selecta Math. (N.S.) \textbf{27} (2021),
  no.~5, Paper No. 88, 71. \MR{4308934}

\bibitem[CZ21b]{ChenZou2}
\bysame, \emph{Local {L}anglands correspondence for unitary groups via theta
  lifts}, Represent. Theory \textbf{25} (2021), 861--896. \MR{4324358}

\bibitem[GI14]{GanIchino}
Wee~Teck Gan and Atsushi Ichino, \emph{Formal degrees and local theta
  correspondence}, Invent. Math. \textbf{195} (2014), no.~3, 509--672.
  \MR{3166215}

\bibitem[GS12]{GanSavin}
Wee~Teck Gan and Gordan Savin, \emph{Representations of metaplectic groups {I}:
  epsilon dichotomy and local {L}anglands correspondence}, Compos. Math.
  \textbf{148} (2012), no.~6, 1655--1694.

\bibitem[GS17]{GanSun}
Wee~Teck Gan and Binyong Sun, \emph{The {Howe} duality conjecture: quaternionic
  case}, Representation Theory, Number Theory, and Invariant Theory, Progr.
  Math., vol. 323, Birkh\"auser/Springer, Cham, 2017, pp.~175--192.

\bibitem[GT16]{GanTakeda}
Wee~Teck Gan and Shuichiro Takeda, \emph{A proof of the {Howe} duality
  conjecture}, J. Amer. Math. Soc. \textbf{29} (2016), no.~2, 473--493.

\bibitem[How79]{Howe1979}
Roger Howe, \emph{{$\theta$}-series and invariant theory}, Automorphic Forms,
  Representations and {$L$}-functions, Part 1, Proc. Sympos. Pure Math.,
  vol.~33, American Mathematical Society, Providence, RI, 1979, pp.~275--285.

\bibitem[How89]{Howe1989}
\bysame, \emph{Transcending classical invariant theory}, J. Amer. Math. Soc.
  \textbf{2} (1989), no.~3, 535--552.

\bibitem[Ish24]{Ishimoto}
Hiroshi Ishimoto, \emph{The endoscopic classification of representations of
  non-quasi-split odd special orthogonal groups}, Int. Math. Res. Not. IMRN
  (2024), no.~14, 10939--11012. \MR{4776199}

\bibitem[KMSW14]{KMSW}
Tasho Kaletha, Alberto M{\'\i}nguez, Sug~Woo Shin, and Paul-James White,
  \emph{Endoscopic classification of representations: inner forms of unitary
  groups}, Preprint, arXiv:1409.3731, 2014.

\bibitem[Kon03]{K}
Takuya Konno, \emph{A note on the {L}anglands classification and irreducibility
  of induced representations of {$p$}-adic groups}, Kyushu J. Math. \textbf{57}
  (2003), no.~2, 383--409.

\bibitem[LM25]{lanardminguez2025}
Thomas Lanard and Alberto M{\'\i}nguez, \emph{An algorithm for
  {A}ubert--{Z}elevinsky duality {\`a} la {M}{\oe}glin--{W}aldspurger},
  Preprint, arXiv:2509.13231, 2025.

\bibitem[Lus77]{Lusztig}
G.~Lusztig, \emph{Irreducible representations of finite classical groups},
  Invent. Math. \textbf{43} (1977), no.~2, 125--175. \MR{463275}

\bibitem[M{\'\i}n08]{Minguez}
Alberto M{\'\i}nguez, \emph{Correspondance de {Howe} explicite~ : paires duales
  de type {II}}, Annales scientifiques de l'\'Ecole Normale Sup\'erieure
  \textbf{4e s{\'e}rie, 41} (2008), no.~5, 717--741 (fr). \MR{2504432}

\bibitem[Mok15]{Mok}
Chung~Pang Mok, \emph{Endoscopic classification of representations of
  quasi-split unitary groups}, Mem. Amer. Math. Soc. \textbf{235} (2015),
  no.~1108.

\bibitem[MW86]{MW}
Colette M{\oe}glin and Jean-Loup Waldspurger, \emph{Sur l'involution de
  {Z}elevinski}, J. Reine Angew. Math. \textbf{372} (1986), 136--177.

\bibitem[Pan20]{PanEta}
Shu-Yen Pan, \emph{On theta and eta correspondences for finite
  symplectic/orthogonal dual pairs}, 2020, Preprint, arXiv:2006.06241.

\bibitem[Pan24a]{PanPreservation}
Shu-Yen Pan, \emph{Generalized preservation principle in finite theta
  correspondence}, Int. Math. Res. Not. IMRN (2024), no.~1, 382--422.
  \MR{4686655}

\bibitem[Pan24b]{PanHowe}
\bysame, \emph{Howe correspondence of unipotent characters for a finite
  symplectic/even-orthogonal dual pair}, Amer. J. Math. \textbf{146} (2024),
  no.~3, 813--869. \MR{4752682}

\bibitem[SZ15]{SunZhu}
Binyong Sun and Chen-Bo Zhu, \emph{Conservation relations for local theta
  correspondence}, J. Amer. Math. Soc. \textbf{28} (2015), no.~4, 939--983.
  \MR{3369906}

\bibitem[Wal90]{Waldspurger1990}
Jean-Loup Waldspurger, \emph{D\'emonstration d'une conjecture de dualit\'e de
  {Howe} dans le cas {$p$}-adique, {$p\ne 2$}}, Festschrift in Honor of {I. I.
  Piatetski-Shapiro} on the Occasion of His Sixtieth Birthday, Part I, Israel
  Math. Conf. Proc., vol.~2, Weizmann, Jerusalem, 1990, pp.~267--324.

\bibitem[Zel80]{Zelevinsky1980}
A.~V. Zelevinsky, \emph{Induced representations of reductive {$p$}-adic groups.
  {II}. {On} irreducible representations of {$\mathrm{GL}(n)$}}, Ann. Sci.
  \'Ecole Norm. Sup. (4) \textbf{13} (1980), no.~2, 165--210. \MR{584084}

\end{thebibliography}
